\documentclass[11pt]{article}
\usepackage[margin=1.05in]{geometry}
\usepackage[T1]{fontenc}
\usepackage{lmodern}
\usepackage{amsmath,amssymb,amsthm,mathtools,bm,mathrsfs}
\usepackage{microtype,enumitem,booktabs,array}
\usepackage[hypertexnames=false,colorlinks=true,linkcolor=blue,citecolor=blue,urlcolor=blue]{hyperref}
\newtheorem{theorem}{Theorem}[section]
\newtheorem{proposition}[theorem]{Proposition}
\newtheorem{lemma}[theorem]{Lemma}

\theoremstyle{definition}
\newtheorem{definition}{Definition}[section]

\newcommand{\R}{\mathbb R}
\newcommand{\Sph}{\mathbb S}
\newcommand{\Om}{\Omega}
\newcommand{\dd}{\,\mathrm d}
\newcommand{\E}{\mathcal E}
\newcommand{\Aform}{\mathfrak a}

\newcommand{\V}{\mathcal V}
\newcommand{\Hh}{\mathcal H_w}
\newcommand{\Ep}{\mathcal E_{\rm pr}}
\newcommand{\so}{\mathfrak{so}}

\newcommand{\esssup}{\operatorname*{ess\,sup}}

\DeclareMathOperator*{\argmin}{arg\,min}
\title{Global Weak Solutions to Sphere-Valued Heat Flows with Dirichlet Data}
\author{
  Yan-Hong Chen\\
  \small Department of Mathematics, College of Information Science and Technology\\ 
  \small Jinan University, Guangzhou 510632, P. R. China\\
  \small \texttt{cyh2017@jnu.edu.cn}
  \and
  Youquan Zheng\\
  \small School of Mathematics, Tianjin University, Tianjin 300072, P. R. China\\
  \small \texttt{zhengyq@tju.edu.cn}
}
\date{}
\begin{document}
\maketitle
\begin{abstract}
We construct global variational weak solutions to sphere-valued heat flows on bounded smooth domains $\Om\subset\R^d$. The energy consists of a single fractional $p$-interaction with a measurable symmetric kernel comparable to $|x-y|^{-d-sp}$, a uniformly elliptic, target-isotropic quadratic local term with measurable coefficients, and a spatially measurable potential uniformly $C^2$ on a neighborhood of the unit ball. 

The proof uses penalized minimizing movements: radial projection bounds the iterates in the unit ball, the penalty recovers the sphere constraint, and angular cancellation identifies the limiting weak equation. We also obtain the purely local counterpart for the skyrmionic map heat flow (SMHF) in stereographic coordinates with fixed boundary trace, and prove a separate purely fractional counterpart with fixed exterior data.
\end{abstract}

\tableofcontents

\section{Introduction}\label{sec:introduction}

Sphere-valued heat flows couple a spatial energy to the pointwise constraint $|u|=1$. We study these flows on bounded smooth domains with time-independent Dirichlet data, allowing a weighted kinetic metric, rough spatial coefficients, and a fractional $p$-energy coupled to a uniformly elliptic local quadratic energy. 

The heat-flow approach to harmonic maps goes back to Eells--Sampson \cite{ES}. For sphere targets, the weak-existence theories of Struwe \cite{Struwe} and Chen--Struwe \cite{ChenStruwe} address the possible concentration of spatial energy. At this level, weak convergence of gradients does not identify the normal term $|\nabla u|^2u$, and the limiting time derivative need not be an admissible spatial test. Compactness, the tangential equation, and dissipation must therefore be justified separately.

Our construction combines the Ginzburg--Landau mechanism of Pu--Guo \cite{PG} with the time-discretization and difference-flux compactness framework of Schikorra--Sire--Wang \cite{SSW}. Their constrained scheme treats fractional $p$-flows for all $0<s<1$ and $1<p<\infty$. Here we minimize an ambient penalized energy and use the same angular compactness mechanism to obtain full dissipation for weighted mixed energies with fixed Dirichlet data. Related work concerns small critical data and long-time behavior \cite{MS}, or weak compactness and numerical approximation
\cite{ABS}. We use the fractional Sobolev framework of \cite{DNPV} and the minimizing-movement viewpoint of \cite{AGS}.

\subsection{Energies and fixed Dirichlet data}\label{sec:setting}
Let $\Om\subset\R^d$, $d\ge1$, be a bounded smooth domain, meaning that $\partial\Om$ is of class $C^\infty$, and let the target be $\Sph^{m-1}\subset\R^m$, $m\ge2$. Set $Q_\Om=\R^{2d}\setminus(\Om^c\times\Om^c)$ and $r(x,y)=|x-y|$. The kinetic space is
\begin{equation}\label{eq:weight}
 \Hh=L^2(\Om,w\dd x;\R^m),\quad 0<w_*\le w(x)\le w^*<\infty,
\end{equation}
with measurable $w$, so that
\begin{equation}\label{eq:metric-equivalence}
 w_*\|v\|_2^2\le\|v\|_{\Hh}^2\le w^*\|v\|_2^2.
\end{equation}
Unless stated otherwise, spatial $L^r$ norms are over $\Om$.

The local term is defined by
\begin{equation}\label{eq:local-form}
 \Aform(v,\xi)=\int_\Om\sum_{i,j=1}^da^{ij}(x)\partial_i v\cdot\partial_j\xi\dd x,
\end{equation}
where $A=(a^{ij})$ is measurable and symmetric, $a_*I\le A(x)\le a^*I$ for constants $0<a_*\le a^*<\infty$, and acts identically on target components. For the single nonlocal term, fix $0<s<1$, $1<p<\infty$, and a
measurable kernel satisfying almost everywhere on $Q_\Om$ off the diagonal
\begin{equation}\label{eq:kernel}
 K(x,y)=K(y,x),\qquad
 \frac{c_K}{|x-y|^{d+sp}}\le K(x,y)\le\frac{C_K}{|x-y|^{d+sp}},
\end{equation}
where $0<c_K\le C_K<\infty$. Write $\delta v(x,y)=v(x)-v(y)$ and $J_p(z)=|z|^{p-2}z$, with $J_p(0)=0$. Define
\begin{align}
 [v]_{K,p}^p&=\iint_{Q_\Om}K(x,y)|\delta v|^p\dd x\dd y,\label{eq:seminorm}\\
 \Ep(v)&=\frac12\Aform(v,v)+\frac1{2p}[v]_{K,p}^p.\label{eq:principal}
\end{align}

The potential $W(x,z)$ is measurable in $x$ and $C^2$ in $z$ on a neighborhood of $\{|z|\le3/2\}$, with uniformly bounded value and first two target derivatives. After a constant shift, assume $W\ge0$ on the sphere. The total energy is
\begin{equation}\label{eq:general-energy}
 \E(u)=\Ep(u)+\int_\Om W(x,u)\dd x.
\end{equation}
A motivating example is the following potential
\begin{equation}\label{eq:W-anisotropy}
 W(x,z)=\tfrac12q(x)\bigl(1-(z\cdot\Phi(x))^2\bigr),\quad q\in L^\infty(\Om),\quad q\ge0,\quad |\Phi|=1,
\end{equation}
where $\Phi$ need only be measurable. With the nonlocal term omitted, the choices $q=\kappa\lambda^2$, $\kappa\ge0$, and $w=\lambda^2$ give the stereographic form of the skyrmionic map heat flow (SMHF) on a bounded smooth planar domain; see Section~\ref{subsec:stereo-models} and the purely local reduction in Proposition~\ref{prop:dirichlet}.

The interior energy space, with its sum norm, is
\begin{equation}\label{eq:V}
 \V=L^2(\Om;\R^m)\cap H^1(\Om;\R^m)\cap W^{s,p}(\Om;\R^m).
\end{equation}
Prescribe a time-independent measurable datum $g_{\rm ext}:\Om^c\to\Sph^{m-1}$ and a fixed boundary trace $g_\partial\in H^{1/2}(\partial\Om;\R^m)$ with
$|g_\partial|=1$. Set
\begin{equation}\label{eq:admissible-classes}
\begin{aligned}
 &\V_g=\{v: v|_\Om\in\V,\quad\Ep(v)<\infty,\quad v=g_{\rm ext}\text{ on }\Om^c,\quad \operatorname{tr}(v|_\Om)=g_\partial\},\\
 &\mathcal A=\{v\in\V_g: |v|=1\text{ a.e. on }\Om\}.
\end{aligned}
\end{equation}
We always assume that $\mathcal A\ne\varnothing$ in this paper.

The zero-data direction space $\V_0$ consists of maps $\eta$ vanishing on $\Om^c$, with $\eta|_\Om\in H^1_0(\Om;\R^m)$ and finite norm
\[
 \|\eta\|_{\V_0}=\|\eta\|_{L^2(\Om)}+\|\nabla\eta\|_{L^2(\Om)}+[\eta]_{K,p}.
\]
For every $u_0\in\mathcal A$, one has $\V_g=u_0+\V_0$. Lemma~\ref{lem:exterior-affine-detailed} proves that $\V_0$ is a complete, separable reflexive space, controls the interior $L^p$ norm, and admits bounded smooth approximation in both its fractional and local norms, including at $sp=1$. The full interaction seminorm encodes the nonlocal Dirichlet condition. The same notation is used componentwise for scalar and matrix fields. In every penalized class, $L^4$ means $L^4(\Om)$.

The fixed-exterior condition is a nonlocal Dirichlet volume constraint in the general framework of nonlocal diffusion and volume-constrained problems developed by Du--Gunzburger--Lehoucq--Zhou \cite{DGLZ12,DGLZ13}. Those works provide the nonlocal vector-calculus and variational background; they do not address the sphere-valued nonlinear evolution considered here. For $p=2$, our principal term has the usual quadratic difference form. Our kernel is comparable to $|x-y|^{-d-sp}$ throughout $Q_\Om$ and therefore has infinite interaction range, unlike finite-horizon models that prescribe data on a bounded exterior interaction layer. Such finite-range kernels do not satisfy the global lower bound in \eqref{eq:kernel} and are outside the present theorem.

The set $Q_\Om$ includes pairs in $\Om\times\Om$ and cross-boundary pairs, but excludes $\Om^c\times\Om^c$. If $K$ is extended symmetrically and nonnegatively to the exterior--exterior region, any finite exterior--exterior energy depending only on the prescribed datum is constant under variations in $\V_0$ and has zero first variation. We do not assume this self-energy is finite and do not define the energy by subtracting it; the energy is defined directly on $Q_\Om$.

For finite-range interactions, Du--Tian--Wright--Yu \cite{DTWY22} construct trace spaces on a finite-thickness exterior interaction region and prove trace and extension theorems for those spaces. This is a finite-range trace theory, not a trace theorem for the present infinite-range kernel; its exterior data space should not be identified with the bulk seminorm used here. Moreover, a componentwise extension need not preserve the sphere constraint, so the compatibility assumption $\mathcal A\ne\varnothing$ remains necessary. Scott--Du \cite{ScottDu24} study another distinct realization of local boundary conditions, using $\Om\times\Om$ energies with position-dependent interaction ranges that localize near the boundary. Those energies omit the cross-boundary pairs included in $Q_\Om$ and lead to different energy spaces and variational formulations.

\subsection{The weak equation}\label{sec:rotation}
For $u\in\mathcal A$ and a bounded zero-data direction $\xi\in\V_0$, write
\begin{equation}\label{eq:first-variation}
\begin{aligned}
 \E'(u)[\xi]={}&\Aform(u,\xi)+\frac12\iint_{Q_\Om}K J_p(\delta u)\cdot\delta\xi\dd x\dd y+\int_\Om D_zW(x,u)\cdot\xi\dd x.
\end{aligned}
\end{equation}
This is an ambient directional pairing on the affine energy space; its principal part $\Ep'(v)[\xi]$ also makes sense for bounded $v\in\V_g$. Set $L_A=-\operatorname{div}(A\nabla)$ and define $L_{K,p}$ by its double-integral pairing. The formal flow in $\Hh$ is
\begin{equation}\label{eq:general-strong}
 wu_t=-P_u\left(L_Au+L_{K,p}u+D_zW(x,u)\right),\quad P_uz=z-(z\cdot u)u.
\end{equation}
The operators are defined by their variational pairings; the projected formula above is only formal at this regularity. The angular formulation below avoids multiplying a distribution by $P_u$. Appendix~\ref{subsec:variations} justifies differentiation in the affine energy topology.

\begin{definition}[Variational weak solution]\label{def:weak}
A global variational weak solution with initial value $u_0\in\mathcal A$ satisfies, for every finite $T$,
\[
 \begin{gathered}
 u|_\Om\in L^\infty(0,T;\V)\cap H^1(0,T;\Hh),\quad u-u_0\in L^\infty(0,T;\V_0),\\
 u(t)\in\mathcal A\quad(t\ge0),\quad u(0)=u_0\text{ in }\Hh,
 \end{gathered}
\]
and, for every $B\in C_c^\infty(\Om\times(0,T);\so(m))$,
\begin{equation}\label{eq:weak-general}
 \int_0^T(u_t,Bu)_{\Hh}\dd t+\int_0^T\E'(u)[Bu]\dd t=0.
\end{equation}
Here $\so(m)$ denotes the skew-symmetric $m\times m$ matrices. Values at each time are taken from the continuous interior $\Hh$ representative, with the fixed exterior part attached. The test field $B$ is extended by zero outside $\Om$.
\end{definition}

Since $B^T=-B$, the field $Bu$ is tangent to the sphere. Lemma~\ref{lem:tangent} extends the angular identity to bounded tangent energy tests using the zero-data density results in the appendix.

\subsection{Global weak existence with full dissipation}\label{sec:main}
\begin{theorem}\label{thm:GL}
Under the assumptions of Section~\ref{sec:setting}, every $u_0\in\mathcal A$ admits a global variational weak solution obtained by penalized minimizing movements. It satisfies
\begin{equation}\label{eq:energy-full}
 \E(u(t))+\int_0^t\|u_\tau\|_{\Hh}^2\dd\tau\le\E(u_0),\qquad t\ge0,
\end{equation}
and its continuous kinetic representative obeys
\begin{equation}\label{eq:time-holder}
 \|u(t)-u(s)\|_{\Hh}\le\E(u_0)^{1/2}|t-s|^{1/2},
 \qquad s,t\ge0.
\end{equation}
At every time it is sphere-valued, equals $g_{\rm ext}$ outside $\Om$, and retains the prescribed trace $g_\partial$. It attains $u(0)=u_0$ in $\Hh$ and, for every finite $T$, satisfies
\[
 u-u_0\in C([0,T];(\V_0)_{\rm weak})\cap L^\infty(0,T;\V_0).
\]
\end{theorem}
The theorem covers all $0<s<1$ and $1<p<\infty$, without a dimension-dependent fractional threshold. Its construction uses a time step $h$ and a penalty parameter $\varepsilon$, with $h,\varepsilon\to0$ and $h/\varepsilon^2\to0$. The discrete maps are genuine minimizers in the ambient affine class, not in its sphere-valued subset. Radial projection gives their unit-ball bound; the penalty estimate recovers the sphere constraint in the limit. Full dissipation refers to the coefficient in \eqref{eq:energy-full}. The proof is given in Section~\ref{sec:GL}, using the independent compactness and angular-continuity results of Section~\ref{sec:compactness}.

\subsection{Proof ideas and organization}
The penalized construction combines three ingredients: compactness of ball-valued interpolants, angular weak continuity, and a discrete semiconvexity estimate. The pointwise ball bound makes principal-energy sublevels compact in the kinetic space, including when $1<p<2$. Skew symmetry cancels the local quadratic gradient products and the nonlocal factor $J_p(\delta v)\cdot B(x)\delta v$. The remaining terms converge by local weak--strong pairing and nonlocal difference-flux compactness. These cancellations apply to ball-valued approximations as well as sphere-valued maps, without differentiating the coefficients or requiring strong convergence of the spatial energy.

For full dissipation, we extend the sphere potential to a nonnegative ambient potential $U$ compatible with radial projection onto the unit ball, and add $(1-|z|^2)^2/(4\varepsilon^2)$. Projection decreases the entire time-step functional, so its ambient minimizers remain ball-valued. Testing their Euler equation by the difference between successive iterates and using $D_z^2U\ge-C_UI$ gives the discrete kinetic coefficient
\[
 1-\frac{h(C_U+\varepsilon^{-2})}{2w_*}.
\]
It tends to $1$ as $h,\varepsilon\to0$ with $h/\varepsilon^2\to0$. The radial penalty force cancels exactly under angular testing, while the penalty-energy bound makes the unscaled sphere defect tend to zero. Full dissipation follows by lower semicontinuity after the nonnegative penalty energy is discarded. 

Section~\ref{sec:compactness} develops the compactness and angular-limit tools for ball-valued approximations. Section~\ref{sec:GL} constructs the penalized iterates and proves Theorem~\ref{thm:GL}. Section~\ref{sec:examples} applies the construction to stereographic SMHF through its purely local counterpart and proves a separate purely fractional result with fixed exterior data. Appendix~\ref{app:proof-supplement} supplies the functional-analytic and affine-space lemmas, bounded smooth density, variational differentiation, and equivalence of angular and tangent testing.

\section{Compactness and angular continuity}\label{sec:compactness}
In this section, we establish the spatial compactness, time-interpolation, and angular-continuity results needed for the penalized construction in Section~\ref{sec:GL}.

\subsection{Compact energy sublevels and product estimates}
\begin{lemma}[Compact sublevels, products, and lower semicontinuity]
\label{lem:basic-analysis}
Under the assumptions of Section~\ref{sec:setting}, identify $\V_g$ with its restrictions to $\Om$ in $\Hh$, keeping $g_{\rm ext}$ outside $\Om$. Set $\Ep=+\infty$ on $\Hh\setminus\V_g$, and define
\[
 \mathcal K_C=\{v\in\V_g:|v|\le1\text{ a.e.},\ \Ep(v)\le C\},\quad 0\le C<\infty.
\]
The following assertions hold.

\smallskip
\noindent\textup{(i)} \textbf{Lower semicontinuity.}
If $v_j\in\V_g$, $\sup_j\|v_j\|_{L^\infty(\R^d)}<\infty$, and $v_j\to v$ in $\Hh$, then
\[
 \Ep(v)\le\liminf_{j\to\infty}\Ep(v_j).
\]
For ball-valued sequences, the same conclusion holds for $\Ep+\int_\Om F(x,\cdot)\dd x$, provided $F$ is measurable in $x$ and
\[
 F(\cdot,0)\in L^1(\Om),\quad |F(x,a)-F(x,b)|\le L|a-b|\quad(|a|,|b|\le1).
\]

\smallskip
\noindent\textup{(ii)} \textbf{Compact sublevels.}
For every $C\ge0$, the set $\mathcal K_C$ is compact in $\Hh$. In particular, every $\Hh$ limit of a sequence in $\mathcal K_C$ still belongs to $\mathcal K_C$ and retains the fixed exterior values and boundary trace.

\smallskip
\noindent\textup{(iii)} \textbf{Affine weak limits.}
Fix $u_0\in\mathcal A$. If $v_j\in\mathcal K_C$ and $v_j\to v$ in $\Hh$, then the whole sequence satisfies
\[
\begin{aligned}
 v_j-u_0&\rightharpoonup v-u_0\quad\text{in }\V_0,\\ \delta v_j&\rightharpoonup\delta v \quad\text{in }L^p(Q_\Om,K\dd x\dd y).
\end{aligned}
\]

\smallskip
\noindent\textup{(iv)} \textbf{Product estimates.}
Let $f,g$ be bounded scalar-, vector-, or matrix-valued maps on $\R^d$ with finite interaction seminorms. Whenever the pointwise product $fg$ is defined,
\[
 [fg]_{K,p}\le\|f\|_\infty[g]_{K,p}+\|g\|_\infty[f]_{K,p}.
\]
If also $f|_\Om,g|_\Om\in H^1(\Om)$, then
\[
 \|\nabla(fg)\|_2\le\|f\|_\infty\|\nabla g\|_2+\|g\|_\infty\|\nabla f\|_2.
\]
Here the $L^\infty$ norms are over $\R^d$, with operator norms for matrix factors.
\end{lemma}
\begin{proof}
\emph{(i) Lower semicontinuity.}
Let $v_j\to v$ in $\Hh$ and $\|v_j\|_{L^\infty(\R^d)}\le M$. The assertion is immediate if $\liminf_j\Ep(v_j)=+\infty$. Otherwise, pass to a subsequence, still indexed by $j$, such that
\[
 \Ep(v_j)\longrightarrow\ell:=\liminf_{k\to\infty}\Ep(v_k)<\infty.
\]
Metric equivalence gives strong $L^2(\Om)$ convergence. After a further subsequence it also gives almost-everywhere convergence in $\Om$. Attach $g_{\rm ext}$ to $v$ outside $\Om$. The exterior parts are fixed, so
\[
 v_j\to v\text{ a.e. on }\R^d,\quad |v|\le M,\quad \delta v_j\to\delta v\text{ a.e. on }Q_\Om.
\]
Fatou's lemma therefore yields
\[
 [v]_{K,p}^p\le\liminf_{j\to\infty}[v_j]_{K,p}^p<\infty.
\]
The kernel lower bound then gives the interior fractional regularity:
\[
 \|v\|_{L^p(\Om)}^p+[v]_{W^{s,p}(\Om)}^p\le M^p|\Om|+c_K^{-1}[v]_{K,p}^p<\infty.
\]
For the local part, ellipticity gives
\[
 \|v_j\|_{H^1(\Om)}^2\le M^2|\Om|+\frac{2}{a_*}\Ep(v_j).
\]
A further subsequence converges weakly in $H^1(\Om)$ to the same $v$, by uniqueness of the strong $L^2$ limit. Continuity of the trace map preserves $\operatorname{tr}v=g_\partial$. Writing $Dv$ for the $m\times d$ Jacobian, boundedness of $A^{1/2}$ and weak lower semicontinuity give
\[
 \Aform(v,v)=\|DvA^{1/2}\|_2^2\le\liminf_{j\to\infty}\|Dv_jA^{1/2}\|_2^2=\liminf_{j\to\infty}\Aform(v_j,v_j).
\]
Thus $v\in\V_g$, and the two spatial estimates imply
\[
\begin{aligned}
 \Ep(v) &\le\frac12\liminf_j\Aform(v_j,v_j)+\frac1{2p}\liminf_j[v_j]_{K,p}^p\le\liminf_j\left(\frac12\Aform(v_j,v_j)+\frac1{2p}[v_j]_{K,p}^p\right)=\ell.
\end{aligned}
\]
For ball-valued maps, $|F(x,v_j)|,|F(x,v)|\le|F(x,0)|+L$, so the potential integrals are finite. Their continuity follows directly from
\begin{equation}\label{eq:potential-Lipschitz}
 \left|\int_\Om[F(x,v_j)-F(x,v)]\dd x\right|\le L|\Om|^{1/2}w_*^{-1/2}\|v_j-v\|_{\Hh}\longrightarrow0.
\end{equation}
Adding this continuous term proves the remaining assertion in (i).

\emph{(ii) Compact sublevels.}
Let $(v_j)\subset\mathcal K_C$. The ball bound and the kernel lower bound imply
\[
 \|v_j\|_{L^p(\Om)}^p+[v_j]_{W^{s,p}(\Om)}^p\le|\Om|+\frac{2pC}{c_K}.
\]
The compact embedding $W^{s,p}(\Om)\hookrightarrow\hookrightarrow L^p(\Om)$ \cite[Theorems~5.4 and~7.1]{DNPV} gives, after extraction,
\[
 v_j\to v\text{ in }L^p(\Om)\text{ and a.e.},\quad |v|\le1.
\]
This convergence is also strong in $\Hh$. Indeed,
\[
 \|v_j-v\|_{\Hh}^2\le w^*
 \begin{cases}
  |\Om|^{1-2/p}\|v_j-v\|_p^2,&p\ge2,\\ 2^{2-p}\|v_j-v\|_p^p,&1<p<2,
 \end{cases}
 \longrightarrow0.
\]
For $p<2$, the second line uses $|v_j-v|\le2$; no embedding of $W^{s,p}(\Om)$ into $L^2(\Om)$ is assumed. By (i), the limit belongs to $\V_g$ and satisfies $\Ep(v)\le C$. Hence $v\in\mathcal K_C$, which proves compactness, including preservation of the exterior values and boundary trace.

\emph{(iii) Affine weak limits.}
Suppose $v_j\in\mathcal K_C$ and $v_j\to v$ in $\Hh$. Part (ii) gives $v\in\mathcal K_C$. Set $\eta_j=v_j-u_0$. Since the data agree, $\eta_j\in\V_0$, and
\[
\begin{aligned}
 \|\eta_j\|_2&\le2|\Om|^{1/2},\quad[\eta_j]_{K,p}&\le(2pC)^{1/p}+[u_0]_{K,p},\quad\|\nabla\eta_j\|_2&\le(2C/a_*)^{1/2}+\|\nabla u_0\|_2.
\end{aligned}
\]
Thus $(\eta_j)$ is bounded in the reflexive space $\V_0$ of Lemma~\ref{lem:exterior-affine-detailed}. Every subsequence has a further subsequence converging weakly to some $\eta\in\V_0$. The continuous inclusion $\V_0\hookrightarrow\Hh$ gives weak $\Hh$ convergence to $\eta$, while the assumed strong convergence gives the limit $v-u_0$. Consequently $\eta=v-u_0$. Since every weak cluster point is identified this way, the whole
sequence converges weakly to $v-u_0$ in $\V_0$.

Finally, the difference map is bounded and linear:
\[
 \delta:\V_0\longrightarrow L^p(Q_\Om,K\dd x\dd y),\quad\|\delta\eta\|_{L^p(Q_\Om,K\dd x\dd y)}=[\eta]_{K,p}\le\|\eta\|_{\V_0}.
\]
Since $\delta u_0\in L^p(Q_\Om,K\dd x\dd y)$, applying this map yields
\[
 \delta v_j=\delta u_0+\delta\eta_j\rightharpoonup\delta u_0+\delta(v-u_0)=\delta v.
\]

\emph{(iv) Product estimates.}
The difference identity
\[
 \delta(fg)=f(x)\delta g+(\delta f)g(y)
\]
and Minkowski's inequality in $L^p(Q_\Om,K\dd x\dd y)$ give
\[
 [fg]_{K,p}\le\|f\|_\infty[g]_{K,p}+\|g\|_\infty[f]_{K,p}.
\]
If both restrictions belong to $H^1(\Om)$, the bounded Sobolev product rule similarly gives
\[
 \nabla(fg)=f\nabla g+(\nabla f)g,\quad\|\nabla(fg)\|_2\le\|f\|_\infty\|\nabla g\|_2+\|g\|_\infty\|\nabla f\|_2.
\]
The ordinary $L^r$ product bound is $\|fg\|_{L^r(\Om)}\le\|f\|_\infty\|g\|_{L^r(\Om)}$ for $r=2,p$.
\end{proof}
\subsection{Compactness of ball-valued time interpolants}\label{subsec:time-compactness}
\begin{lemma}[Time compactness in the affine energy space]\label{lem:time-compactness}
Let $h\downarrow0$ along a sequence. For each $h$, let $(z_h^n)_{n\ge0}\subset\V_g$ be ball-valued maps with $z_h^0=u_0$, where $u_0\in\mathcal A$ is fixed. Suppose that a constant $C_*$ and, for every finite $T$, a constant $D_T$ independent of $h$ satisfy
\[
 \sup_{h,n}\Ep(z_h^n)\le C_*,\qquad\sum_{n=1}^{\lceil T/h\rceil}\frac{\|z_h^n-z_h^{n-1}\|_{\Hh}^2}{h}\le D_T.
\]
For $I_n=((n-1)h,nh]$, define
\[
 z_h(t)=z_h^n,\qquad\widetilde z_h(t)=(1-\theta)z_h^{n-1}+\theta z_h^n,\qquad \theta=\frac{t-(n-1)h}{h},
\]
and set $z_h(0)=\widetilde z_h(0)=u_0$. There are a subsequence and a map $u$ such that, on every finite time interval,
\begin{align}
 \widetilde z_h\longrightarrow u\quad\text{ in }C([0,T];\Hh),\label{eq:C-compact}\\
 \sup_{0\le t\le T}\|z_h(t)-u(t)\|_{\Hh}\longrightarrow0,\label{eq:u-uniform}\\
 \partial_t\widetilde z_h\rightharpoonup u_t \quad\text{ in }L^2(0,T;\Hh).\label{eq:time-weak}
\end{align}
The limit satisfies $u(0)=u_0$, $u(t)\in\mathcal K_{C_*}$ for every $t\ge0$, and
\[
 \begin{gathered}
 u|_\Om\in H^1(0,T;\Hh)\cap C([0,T];\V_{\rm weak})\cap L^\infty(0,T;\V),\\
 u-u_0\in C([0,T];(\V_0)_{\rm weak})\cap L^\infty(0,T;\V_0).
 \end{gathered}
\]
After a further common subsequence, $z_h\to u$ almost everywhere on $\R^d\times(0,T)$, with the fixed exterior part understood. Moreover, for every $1<q<\infty$,
\[
 z_h-u_0\rightharpoonup u-u_0,\qquad\widetilde z_h-u_0\rightharpoonup u-u_0\quad\text{in }L^q(0,T;\V_0).
\]
In particular, both interaction differences converge weakly to
$\delta u$ in $L^p((0,T)\times Q_\Om,K\dd t\dd x\dd y)$. 
\end{lemma}
\begin{proof}
We first work on a fixed interval $[0,T]$ and identify the limit in the kinetic and energy spaces. A diagonal extraction in the last step will make the subsequence common to all finite time intervals.

\emph{1. Compact range and time-interpolation estimates.}
The exterior and trace conditions are affine, so both interpolants belong to $\V_g$. Convexity of the unit ball and of $\Ep$ gives, on $I_n$,
\[
 |\widetilde z_h(t)|\le1,\qquad\Ep(\widetilde z_h(t))\le(1-\theta)\Ep(z_h^{n-1})+\theta\Ep(z_h^n)\le C_*.
\]
Thus $z_h(t)$ and $\widetilde z_h(t)$ lie in the same compact set $\mathcal K_{C_*}\subset\Hh$ from Lemma~\ref{lem:basic-analysis}.

Put $d_h^n=z_h^n-z_h^{n-1}$. On each time cell,
\[
 \partial_t\widetilde z_h=\frac{d_h^n}{h},\qquad z_h-\widetilde z_h=(1-\theta)d_h^n.
\]
Since the assumed increment sum includes the entire last cell meeting $[0,T]$, these identities imply
\begin{equation}\label{eq:time-bound}
 \int_0^T\|\partial_t\widetilde z_h\|_{\Hh}^2\dd t \le\sum_{n=1}^{\lceil T/h\rceil}\frac{\|d_h^n\|_{\Hh}^2}{h}\le D_T.
\end{equation}
The affine interpolant is continuous across the time nodes. Hence Cauchy--Schwarz in time gives
\begin{equation}\label{eq:equicont}
 \|\widetilde z_h(t)-\widetilde z_h(r)\|_{\Hh}\le D_T^{1/2}|t-r|^{1/2},\qquad r,t\in[0,T].
\end{equation}
Also, $\|d_h^n\|_{\Hh}^2\le hD_T$ for every cell meeting $(0,T]$, so
\begin{equation}\label{eq:interpolant-sup}
 \sup_{0\le t\le T}\|z_h(t)-\widetilde z_h(t)\|_{\Hh}^2\le\max_{1\le n\le\lceil T/h\rceil}\|d_h^n\|_{\Hh}^2\le hD_T.
\end{equation}
On a complete cell, direct integration gives the sharper identity
\[
 \int_{I_n}\|z_h-\widetilde z_h\|_{\Hh}^2\dd t=h\|d_h^n\|_{\Hh}^2\int_0^1(1-\theta)^2\dd\theta=\frac h3\|d_h^n\|_{\Hh}^2.
\]
Summing over the first $m$ complete cells yields
\begin{equation}\label{eq:interpolant-L2}
 \int_0^{mh}\|z_h-\widetilde z_h\|_{\Hh}^2\dd t=\frac{h^2}{3}\int_0^{mh}\|\partial_t\widetilde z_h\|_{\Hh}^2\dd t.
\end{equation}

\emph{2. The kinetic limit and its time derivative.}
Compact range and \eqref{eq:equicont} allow us to apply the metric Arzel\`a--Ascoli theorem to the continuous curves $\widetilde z_h$.
After extraction, $\widetilde z_h\to u$ in $C([0,T];\Hh)$. Although $z_h$ need not be continuous, \eqref{eq:interpolant-sup} gives
\[
 \sup_{t\le T}\|z_h(t)-u(t)\|_{\Hh}\le(hD_T)^{1/2}+\sup_{t\le T}\|\widetilde z_h(t)-u(t)\|_{\Hh}\longrightarrow0.
\]
This proves \eqref{eq:C-compact}--\eqref{eq:u-uniform}, and convergence at $t=0$ gives $u(0)=u_0$.

By \eqref{eq:time-bound}, a further subsequence satisfies $\partial_t\widetilde z_h\rightharpoonup g$ in $L^2(0,T;\Hh)$. For $a\in\Hh$ and $\varphi\in C_c^\infty(0,T)$, integration by parts on the time cells has no interior node terms, since $\widetilde z_h$ is continuous. Passing to the limit gives
\[
\begin{aligned}
 \int_0^T(u,a)_{\Hh}\varphi'\dd t&=\lim_{h\to0}\int_0^T(\widetilde z_h,a)_{\Hh}\varphi'\dd t=-\lim_{h\to0}\int_0^T(\partial_t\widetilde z_h,a)_{\Hh}\varphi\dd t =-\int_0^T(g,a)_{\Hh}\varphi\dd t.
\end{aligned}
\]
Thus $g=u_t$ in the distributional sense and $u\in H^1(0,T;\Hh)$, which proves \eqref{eq:time-weak}. 

\emph{3. Fixed data and weak energy-space continuity.}
Attach the prescribed exterior part $g_{\rm ext}$ to $u(t)$. The set $\mathcal K_{C_*}$ is closed in $\Hh$, so the uniform kinetic convergence implies
\[
 u(t)\in\mathcal K_{C_*}\subset\V_g\quad(0\le t\le T).
\]
In particular, the exterior values and boundary trace are retained at \emph{every} time. To obtain uniform energy-space bounds, note that for every $v\in\mathcal K_{C_*}$,
\[
\begin{gathered}
 \|v\|_2\le|\Om|^{1/2},\quad\|v\|_p\le|\Om|^{1/p},\quad\|\nabla v\|_2\le(2C_*/a_*)^{1/2},\quad [v]_{K,p}\le(2pC_*)^{1/p},\\
 [v|_\Om]_{W^{s,p}(\Om)}\le c_K^{-1/p}[v]_{K,p}, \quad [v-u_0]_{K,p}\le[v]_{K,p}+[u_0]_{K,p}.
\end{gathered}
\]
Together with the ordinary $L^2$ and gradient triangle inequalities, these estimates give
\[
 M_*:=\sup_{v\in\mathcal K_{C_*}}\bigl(\|v|_\Om\|_{\V}+\|v-u_0\|_{\V_0}\bigr)<\infty.
\]
Set $\eta=u-u_0$. By Lemmas~\ref{lem:weak-spatial-continuity} and~\ref{lem:exterior-affine-detailed}, both $\V$ and $\V_0$ are separable and reflexive and embed continuously and injectively in $\Hh$. The curves $u|_\Om$ and $\eta$ are $\Hh$-continuous and have the uniform bounds above. Lemma~\ref{lem:weak-spatial-continuity} therefore yields
\[
\begin{gathered}
 u|_\Om\in C([0,T];\V_{\rm weak})\cap L^\infty(0,T;\V),\\\eta\in C([0,T];(\V_0)_{\rm weak})\cap L^\infty(0,T;\V_0).
\end{gathered}
\]

\emph{4. Weak convergence in the affine energy space.}
For either interpolant $v_h\in\{z_h,\widetilde z_h\}$, put $\eta_h=v_h-u_0$. These are strongly $\V_0$-measurable step or piecewise affine functions, and Step~3 gives $\sup_h\|\eta_h\|_{L^\infty(0,T;\V_0)}\le M_*$.
Fix $1<q<\infty$. The uniform kinetic convergence gives
\[
 \|\eta_h-\eta\|_{L^q(0,T;\Hh)}\le T^{1/q}\sup_{t\le T}\|v_h(t)-u(t)\|_{\Hh}\longrightarrow0.
\]
Reflexivity of $L^q(0,T;\V_0)$ gives a weakly convergent further subsequence of every subsequence. If its weak limit is $b$, the continuous injection into $L^q(0,T;\Hh)$ identifies $b$ with $\eta$.
All weak cluster points are therefore the same, and
\[
 \eta_h\rightharpoonup\eta\quad\text{in }L^q(0,T;\V_0).
\]
This holds along the whole chosen sequence for each $q$.

The difference map is bounded, since
\[
 \|\delta\zeta\|_{L^p(Q_\Om,K\dd x\dd y)}=[\zeta]_{K,p}\le\|\zeta\|_{\V_0}\qquad(\zeta\in\V_0).
\]
Applying this map with $q=p$, and the spatial inclusions with $q=p$ and $q=2$, gives for both interpolants
\[
\begin{gathered}
 \delta v_h=\delta u_0+\delta\eta_h\rightharpoonup\delta u\quad\text{in }L^p((0,T)\times Q_\Om,K\dd t\dd x\dd y),\\
 v_h|_\Om\rightharpoonup u|_\Om\quad\text{in }L^p(0,T;W^{s,p}(\Om)),\\
 v_h|_\Om\rightharpoonup u|_\Om\quad\text{in }L^2(0,T;H^1(\Om)).
\end{gathered}
\]

\emph{5. One subsequence on all finite time intervals.}
Apply the preceding construction successively on $[0,k]$, $k\in\mathbb N$, using nested subsequences. At each stage the uniform kinetic convergence also gives strong $L^2(\Om\times(0,k))$ convergence of $z_h$; extract
further to obtain almost-everywhere convergence there. If $u^{(k)}$ denotes the limit on $[0,k]$, uniqueness of the strong kinetic limit on overlapping intervals gives
\[
 u^{(k+1)}|_{[0,k]}=u^{(k)}.
\]
Write $(h_j^{(k)})_j$ for the nested subsequences and take $h_j=h_j^{(j)}$. Define $u|_{[0,k]}=u^{(k)}$. For each fixed $k$, the tail of this diagonal sequence is a subsequence of the $k$th one.
Consequently, all the preceding convergences hold on every finite horizon, and
\[
 z_{h_j}\to u\quad\text{a.e. on }\Om\times(0,\infty),\quad z_{h_j}=u=g_{\rm ext}\quad\text{on }\Om^c\times(0,\infty).
\]
The almost-everywhere convergence thus holds on $\R^d\times(0,\infty)$ with the fixed exterior part understood.

Finally, relabel the diagonal sequence by $h$. For $t_h\to t$ in $[0,T]$, uniform kinetic convergence and continuity of $u$ give
\[
 \|z_h(t_h)-u(t)\|_{\Hh}\le\sup_{\tau\le T}\|z_h(\tau)-u(\tau)\|_{\Hh}+\|u(t_h)-u(t)\|_{\Hh}\longrightarrow0.
\]
Lemma~\ref{lem:basic-analysis} then gives the endpoint lower bound
\[
 \Ep(u(t))\le\liminf_{h\to0}\Ep(z_h(t_h)).\qedhere
\]
\end{proof}

\subsection{Weak continuity of the angular first variation}\label{subsec:angular-continuity}
We identify the weak limit of the tangential first variation without
strong convergence of the spatial energy. The cancellation identities
below reduce the local part to a weak--strong pairing and the nonlocal
part to the subsequent difference-flux lemma.

\begin{samepage}
\begin{lemma}\label{lem:cancellation}
Let $B\in C_c^\infty(\Om;\so(m))$, extended by zero to $\Om^c$, and let
\[
 \begin{gathered}
 v:\R^d\to\R^m,\quad\|v\|_{L^\infty(\R^d)}+[v]_{K,p}<\infty,\quad v|_\Om\in H^1(\Om;\R^m).
 \end{gathered}
\]
Then
\begin{align}
 \Aform(v,Bv)&=\int_\Om\sum_{i,j}a^{ij}\partial_i v\cdot(\partial_jB)v\dd x,\label{eq:local-cancel}\\
 J_p(\delta v)\cdot\delta(Bv)&=J_p(\delta v)\cdot(B(x)-B(y))v(y).\label{eq:nonlocal-cancel}
\end{align}
\end{lemma}
\end{samepage}
\begin{proof}
The product rule and $A^T=A$, $B^T=-B$ give
\[
\begin{aligned}
 S&:=\sum_{i,j}a^{ij}\partial_i v\cdot B\partial_jv,\quad
 2S=\sum_{i,j}a^{ij}\bigl(\partial_i v\cdot B\partial_jv+\partial_j v\cdot B\partial_i v\bigr)=0,\\
 \Aform(v,Bv)&=\int_\Om\sum_{i,j}a^{ij}\partial_i v\cdot(\partial_jB)v\dd x+\int_\Om S\dd x=\int_\Om\sum_{i,j}a^{ij}\partial_i v\cdot(\partial_jB)v\dd x,
\end{aligned}
\]
which proves \eqref{eq:local-cancel}. For the nonlocal term, no spatial derivative of $v$ is needed:

\[
 \delta(Bv)=B(x)\delta v+\delta B\,v(y),\quad J_p(\delta v)\cdot B(x)\delta v=0,
\]
which gives \eqref{eq:nonlocal-cancel}. 
\end{proof}

\begin{lemma}\label{lem:flux}
Let $0<s<1$, $1<p<\infty$, $0<T<\infty$, and let $K$ satisfy \eqref{eq:kernel}. Assume
\[
\begin{gathered}
 f_j\to f,\quad g_j\to g\quad\text{a.e. on }\R^d\times(0,T),\\
 C_f:=\sup_j\int_0^T[f_j]_{K,p}^p\dd t<\infty,\quad
 M:=\sup_j\|g_j\|_{L^\infty(\R^d\times(0,T))}<\infty.
\end{gathered}
\]
For every fixed matrix field $B$ with $\int_0^T[B]_{K,p}^p\dd t<\infty$,
\begin{align}\label{eq:flux-weak}
 &\int_0^T\!\iint K J_p(\delta f_j)\cdot\delta B\,g_j(y,t)\dd x\dd y\dd t\longrightarrow
 \int_0^T\!\iint K J_p(\delta f)\cdot\delta B\,g(y,t)\dd x\dd y\dd t.
\end{align}
\end{lemma}
This is a kernel version of the compactness mechanism in \cite{SSW}.
\begin{proof}
We first prove weak convergence of their tensor flux in a kernel-weighted Lebesgue space and then pair it with $\delta B$. Put
\[
 p'=\frac p{p-1},\quad D=(Q_\Om\setminus\{x=y\})\times(0,T),\quad\dd\nu=K(x,y)\dd x\dd y\dd t,
\]
and set $F_j=J_p(\delta f_j)\otimes g_j(y,t)$ and $F=J_p(\delta f)\otimes g(y,t)$. Matrix contractions use the Frobenius inner product.

The sets
\[
 D_k=D\cap\{|x|\le k,\ |y|\le k,\ |x-y|\ge k^{-1}\}
\]
increase to $D$ and have finite $\nu$-measure by the kernel upper bound. Let $Z\subset\R^d\times(0,T)$ be a null set outside which both given convergences hold. Fubini's theorem on bounded boxes gives
\[
 \nu\bigl(D_k\cap\{(x,t)\in Z\text{ or }(y,t)\in Z\}\bigr)=0.
\]
Taking the union over $k$ and using continuity of $J_p$, we obtain $F_j\to F$ $\nu$-almost everywhere on $D$. With $C_0=M C_f^{1/p'}$, the energy bound and Fatou's lemma give
\[
\begin{aligned}
 \|F_j\|_{L^{p'}(\nu)}^{p'} \le M^{p'}\int_0^T[f_j]_{K,p}^p\dd t\le C_0^{p'},\quad\|F\|_{L^{p'}(\nu)}^{p'}\le\liminf_j\|F_j\|_{L^{p'}(\nu)}^{p'}\le C_0^{p'}.
\end{aligned}
\]

For measurable $E\subset D_k$, H\"older's inequality yields
\[
 \sup_j\int_E|F_j|\dd\nu\le C_0\nu(E)^{1/p}.
\]
Thus $(F_j)$ is uniformly integrable on $D_k$. Almost-everywhere convergence and Vitali's theorem imply
\[
 \|F_j-F\|_{L^1(D_k,\nu)}\longrightarrow0\qquad(k\text{ fixed}).
\]

For any $\Xi\in L^p(D,\nu)$, let $\Xi_k=\mathbf1_{D_k}\mathbf1_{\{|\Xi|\le k\}}\Xi$. Then $\|\Xi_k\|_\infty\le k$ and $\|\Xi-\Xi_k\|_{L^p(\nu)}\to0$ by dominated convergence. Splitting the pairing and applying H\"older with respect to $\nu$ gives
\[
\begin{aligned}
 \left|\int_D(F_j-F):\Xi\dd\nu\right|&\le k\|F_j-F\|_{L^1(D_k,\nu)}+\bigl(\|F_j\|_{L^{p'}(\nu)}+\|F\|_{L^{p'}(\nu)}\bigr)\|\Xi-\Xi_k\|_{L^p(\nu)}.
\end{aligned}
\]
First let $j\to\infty$ with $k$ fixed, and then let $k\to\infty$:
\[
 \limsup_{j\to\infty}\left|\int_D(F_j-F):\Xi\dd\nu\right|\le2C_0\|\Xi-\Xi_k\|_{L^p(\nu)}\longrightarrow0.
\]
Hence $F_j\rightharpoonup F$ in $L^{p'}(D,\nu)$. Finally,
\[
 \|\delta B\|_{L^p(\nu)}^p=\int_0^T[B]_{K,p}^p\dd t<\infty,\quad F_j:\delta B=J_p(\delta f_j)\cdot\delta B\,g_j(y,t).
\]
Taking $\Xi=\delta B$ proves \eqref{eq:flux-weak}.
\end{proof}

\begin{proposition}[Weak continuity of the angular first variation]\label{prop:angular-cont}
Let $\Om_T=\Om\times(0,T)$ and assume
\[
\begin{gathered}
 z_j(t)\in\V_g,\quad |z_j|\le1,\quad z_j=z=g_{\rm ext}\quad\text{on }\Om^c\times(0,T),\\
 z_j\to z\quad\text{in }L^2(\Om_T)\text{ and a.e. on }\Om_T,\quad \sup_j\esssup_{0<t<T}\Ep(z_j(t))\le C<\infty.
\end{gathered}
\]
For every $B\in C_c^\infty(\Om_T;\so(m))$, extended by zero outside,
\begin{equation}\label{eq:angular-cont}
 \int_0^T\Ep'(z_j)[Bz_j]\dd t\longrightarrow\int_0^T\Ep'(z)[Bz]\dd t.
\end{equation}
\end{proposition}
\begin{proof}
\emph{The limit map and its energy class.}
The almost-everywhere convergence gives $|z|\le1$. By Fubini's theorem, there is one null set $N\subset(0,T)$ such that, for every $t\notin N$, all $z_j(t)$ belong to $\mathcal K_C$ and $z_j(x,t)\to z(x,t)$ for almost every $x\in\Om$. Since $|z_j-z|^2\le4$, dominated convergence gives
\[
 \|z_j(t)-z(t)\|_{\Hh}^2=\int_\Om w(x)|z_j(x,t)-z(x,t)|^2\dd x\longrightarrow0\quad(t\notin N).
\]
The closedness in Lemma~\ref{lem:basic-analysis} therefore yields
\[
 z(t)\in\mathcal K_C\subset\V_g\qquad(t\notin N).
\]
In particular, $z$ retains both the fixed exterior data and the boundary trace for almost every time.

Fix $u_0\in\mathcal A$. The bounds on $\mathcal K_C$ give
\[
 \operatorname*{ess\,sup}_{0<t<T}\left(\sup_j\|z_j(t)-u_0\|_{\V_0}+\|z(t)-u_0\|_{\V_0}\right)<\infty.
\]
The maps $z_j-u_0$ and $z-u_0$ are strongly $\Hh$ measurable. Lemma~\ref{lem:weak-spatial-continuity}, together with the space identification in Lemma~\ref{lem:exterior-affine-detailed}, gives
\[
 z_j-u_0,\ z-u_0\in L^\infty(0,T;\V_0).
\]
The product estimates in Lemma~\ref{lem:basic-analysis} and the compact support of $B$ make $Bz_j$ and $Bz$ admissible zero-data energy tests.

\emph{Local term.}
The energy bound gives
\[
 \sup_j\|\nabla z_j\|_{L^2(\Om_T)}^2\le\frac{2CT}{a_*}.
\]
For any weak cluster point $\nabla z_{j_k}\rightharpoonup G$, $\psi\in C_c^\infty(\Om_T;\R^m)$, and $i=1,\ldots,d$,
\[
\begin{aligned}
 \int_{\Om_T}G_i\cdot\psi\dd x\dd t &=\lim_{k\to\infty}\int_{\Om_T}\partial_i z_{j_k}\cdot\psi\dd x\dd t=-\lim_{k\to\infty}\int_{\Om_T}z_{j_k}\cdot\partial_i\psi\dd x\dd t=-\int_{\Om_T}z\cdot\partial_i\psi\dd x\dd t.
\end{aligned}
\]
Thus $G_i=\partial_i z$ and, along the whole sequence,
\[
 \nabla z_j\rightharpoonup\nabla z\quad\text{in }L^2(\Om_T).
\]
For each $\alpha=1,\ldots,d$,
\[
 \left\|\sum_{\beta=1}^d a^{\alpha\beta}(\partial_\beta B)(z_j-z)\right\|_{L^2(\Om_T)}\le C_A\|\nabla B\|_\infty\|z_j-z\|_{L^2(\Om_T)}\longrightarrow0.
\]
By \eqref{eq:local-cancel},
\[
\begin{aligned}
 \int_0^T\Aform(z_j,Bz_j)\dd t&=\int_{\Om_T}\sum_{\alpha,\beta}a^{\alpha\beta}\partial_\alpha z_j\cdot(\partial_\beta B)z_j\dd x\dd t\\
 &\longrightarrow\int_{\Om_T}\sum_{\alpha,\beta}a^{\alpha\beta}\partial_\alpha z\cdot(\partial_\beta B)z\dd x\dd t=\int_0^T\Aform(z,Bz)\dd t.
\end{aligned}
\]

\emph{Nonlocal and potential terms.}
By \eqref{eq:nonlocal-cancel} and Lemma~\ref{lem:flux}, with $f_j=g_j=z_j$,
\[
\begin{aligned}
 &\int_0^T\!\iint KJ_p(\delta z_j)\cdot\delta(Bz_j)\dd x\dd y\dd t=\int_0^T\!\iint KJ_p(\delta z_j)\cdot\delta B\,z_j(y,t)\dd x\dd y\dd t\\
 &\quad\longrightarrow\int_0^T\!\iint KJ_p(\delta z)\cdot\delta B\,z(y,t)\dd x\dd y\dd t=\int_0^T\!\iint KJ_p(\delta z)\cdot\delta(Bz)\dd x\dd y\dd t.
\end{aligned}
\]
Together with the local limit, this proves \eqref{eq:angular-cont}.
\end{proof}

\section{Penalized minimizing movements and full dissipation}\label{sec:GL}
We prove Theorem~\ref{thm:GL} by minimizing an ambient penalized energy. Radial projection keeps the iterates in the unit ball; ambient variations and semiconvexity then give a discrete dissipation coefficient tending to $1$. The compactness and angular-continuity results of Section~\ref{sec:compactness} identify the limit. Throughout this section, write $E_0=\E(u_0)$.

\subsection{Extension of the target potential}
Let $Rz=z/\max\{1,|z|\}$ be the metric projection onto the closed unit ball.
\begin{lemma}\label{lem:extension}
Under the potential assumptions of Section~\ref{sec:setting}, there exists $U:\Om\times\R^m\to\R$, measurable in $x$ and $C^2$ in $z$, whose value and first two target derivatives are uniformly bounded on the unit ball.
For almost every $x\in\Om$, the following hold with a uniform constant $C_U\ge0$:
\begin{equation}\label{eq:U-properties}
 \begin{gathered}
 U(x,z)\ge0,\quad U(x,Rz)\le U(x,z),\quad D_z^2U(x,z)\ge-C_U I\quad(z\in\R^m),\\
 U(x,z)=W(x,z)\quad(|z|=1),\\ D_zU(x,z)\cdot\tau=D_zW(x,z)\cdot\tau\quad(|z|=1,\ \tau\cdot z=0).
 \end{gathered}
\end{equation}
\end{lemma}
\begin{proof}
Let
\[
U(x,z)=
\begin{cases}
\chi(|z|)\,W\!\left(x,\dfrac z{|z|}\right),&z\ne0,\\[2mm]
0,&z=0,
\end{cases}
\]
where $\chi\in C^\infty([0,\infty))$ is chosen so that
\[
0\le\chi\le1,\quad\chi(r)=0\ (0\le r\le\tfrac12),\quad\chi(r)=1\ (r\ge\tfrac34),\qquad \chi'(r)\geq 0 (r\geq 0).
\]
Since $U$ vanishes on $|z|\le1/2$, it is measurable in $x$ and $C^2$ in $z$, including at the origin. Also,
\[
U(x,z)=W(x,z)\quad (|z|=1),\quad U(x,Rz)=U(x,z)\quad(z\in\R^m).
\]

For $|z|\ge1/2$,
\[
\left|D\frac z{|z|}\right|\le C|z|^{-1},\quad
\left|D^2\frac z{|z|}\right|\le C|z|^{-2},
\]
hence
\[
|U|+|D_zU|+|D_z^2U|\le C,\quad D_z^2U\ge-C_UI .
\]
Moreover,
\[
U\ge0,\quad D_zU(x,z)\cdot\tau=D_zW(x,z)\cdot\tau\quad(|z|=1,\ \tau\cdot z=0),
\]
because
\[
\frac{d}{dt}U(x,\gamma(t))\Big|_{t=0}=\frac{d}{dt}W(x,\gamma(t))\Big|_{t=0}
\]
for every sphere curve $\gamma(0)=z$, $\gamma'(0)=\tau$. Thus \eqref{eq:U-properties} holds.
\end{proof}

For the anisotropy \eqref{eq:W-anisotropy}, one may use the following simpler
extension
\begin{equation}\label{eq:anisotropy-extension}
 U(x,z)=\frac12q(x)\bigl(|z|^2-(z\cdot\Phi(x))^2\bigr).
\end{equation}
Indeed, $D_z^2U=q(I-\Phi\otimes\Phi)\ge0$ and, for $|z|>1$, $U(x,Rz)=|z|^{-2}U(x,z)\le U(x,z)$. Also $D_zU-D_zW=qz$ is radial on the sphere. Thus \eqref{eq:U-properties} holds with $C_U=0$. This extension has at most quadratic growth and a bounded Hessian in the variable $z$.

\subsection{Ambient minimization and ball invariance}
For $\varepsilon>0$, define on $\V_g\cap L^4$ the ambient energy
\begin{equation}\label{eq:GL-energy}
\E_\varepsilon(v)=\Ep(v)+\int_\Om U(x,v)\dd x + \frac1{4\varepsilon^2}\int_\Om(1-|v|^2)^2\dd x.
\end{equation}
Starting from $z^0=u_0$, choose
\begin{equation}\label{eq:GL-step}
 z^n\in\argmin_{v\in\V_g\cap L^4}\left\{\E_\varepsilon(v)+\frac1{2h}\|v-z^{n-1}\|_{\Hh}^2\right\}.
\end{equation}
The $L^4(\Om)$ condition makes the penalty finite. It is imposed on the minimization class, rather than deduced from a Sobolev embedding. We use the extension constructed in Lemma~\ref{lem:extension}, or the quadratic extension \eqref{eq:anisotropy-extension}, so its potential integral is finite on this class.
\begin{lemma}\label{lem:ball}
Every step in \eqref{eq:GL-step} has a minimizer, and every minimizer satisfies $|z^n|\le1$ almost everywhere.
\end{lemma}
\begin{proof}
Fix $h,\varepsilon>0$ and suppose that the previous iterate $b=z^{n-1}$ belongs to $\V_g\cap L^4(\Om)$ and satisfies $|b|\le1$. For this step, write
\[
 \mathcal C=\V_g\cap L^4(\Om),\quad \mathscr J_n(v)=\E_\varepsilon(v)+\frac1{2h}\|v-b\|_{\Hh}^2,\quad m_n=\inf_{v\in\mathcal C}\mathscr J_n(v).
\]
All terms in $\mathscr J_n$ are nonnegative, and $b$ is admissible, so
\[
 0\le m_n\le\mathscr J_n(b)=\E_\varepsilon(b)<\infty.
\]

\emph{1. Radial projection.}
Let $v\in\mathcal C$ and recall $Rz=z/\max\{1,|z|\}$. Since $R$ is $1$-Lipschitz and fixes the unit sphere, it preserves the data:
\[
 Rv=g_{\rm ext}\quad\text{on }\Om^c,\quad\operatorname{tr}(Rv)=R(\operatorname{tr}v)=R(g_\partial)=g_\partial.
\]
The nonlocal energy decreases because
\[
 |Rv(x)-Rv(y)|\le|v(x)-v(y)|,\quad [Rv]_{K,p}\le[v]_{K,p}.
\]
To treat the local energy, use the Sobolev chain rule to write
\[
 D(Rv)=Q(v)Dv\quad\text{a.e.},\quad
 Q(v)=
 \begin{cases}
 I,&|v|\le1,\\ |v|^{-1}(I-\widehat v\otimes\widehat v),&|v|>1,
 \end{cases}
 \quad \widehat v=\frac v{|v|}\quad(|v|>1).
\]
On $\{|v|\le1\}$, the maps $Rv$ and $v$ agree, so locality of weak gradients justifies the choice $Q=I$, including on $\{|v|=1\}$. Since $\|Q(v)\|_{\rm op}\le1$ and the local form is target-isotropic,
\[
 \Aform(Rv,Rv)=\int_\Om|Q(v)DvA^{1/2}|^2\dd x\le\int_\Om|DvA^{1/2}|^2\dd x=\Aform(v,v).
\]
Thus $Rv\in\V_g$; also $|Rv|\le1$ and $\Om$ is bounded, so $Rv\in L^4(\Om)$ and hence $Rv\in\mathcal C$.
The remaining terms satisfy
\[
 \begin{gathered}
 U(x,Rv)\le U(x,v),\quad (1-|Rv|^2)^2=(1-|v|^2)^2\mathbf1_{\{|v|\le1\}},\\
 |Rv-b|=|Rv-Rb|\le|v-b|.
 \end{gathered}
\]
Here the first inequality is \eqref{eq:U-properties}, and the last uses $Rb=b$. Combining these comparisons gives
\[
 \mathscr J_n(v)-\mathscr J_n(Rv)\ge\frac1{4\varepsilon^2}\int_{\Om\cap\{|v|>1\}}(1-|v|^2)^2\dd x\ge0.
\]

\emph{2. Existence of an ambient minimizer.}
Choose $v_j\in\mathcal C$ with $\mathscr J_n(v_j)\le m_n+j^{-1}$, and set $r_j=Rv_j$. Step~1 gives
\[
 m_n\le\mathscr J_n(r_j)\le\mathscr J_n(v_j)\le m_n+j^{-1},\quad\Ep(r_j)\le\mathscr J_n(r_j)\le\E_\varepsilon(b)+1.
\]
Thus $(r_j)$ lies in the compact set $\mathcal K_{\E_\varepsilon(b)+1}$ of Lemma~\ref{lem:basic-analysis}.
After extraction,
\[
 r_j\longrightarrow z^n\quad\text{in }\Hh,\quad z^n\in\mathcal K_{\E_\varepsilon(b)+1}\subset\V_g,\qquad |z^n|\le1.
\]
In particular, $z^n\in L^4(\Om)$ and hence $z^n\in\mathcal C$. For fixed $\varepsilon$, the integrand
\[
 F_\varepsilon(x,a)=U(x,a)+\frac{(1-|a|^2)^2}{4\varepsilon^2}
\]
is uniformly Lipschitz in $a$ on the unit ball. Its integral is therefore continuous under this convergence by \eqref{eq:potential-Lipschitz}. Together with lower semicontinuity of $\Ep$ and continuity of the kinetic
term, this yields
\[
 m_n\le\mathscr J_n(z^n)\le\liminf_{j\to\infty}\mathscr J_n(r_j)=m_n.
\]
Thus $z^n$ minimizes over the original ambient class $\mathcal C$.

\emph{3. Every minimizer is ball-valued.}
Let $z$ be any minimizer of $\mathscr J_n$ in $\mathcal C$. Since $Rz\in\mathcal C$, minimality and the comparison in Step~1 give
\[
 0\le\frac1{4\varepsilon^2}\int_{\Om\cap\{|z|>1\}}(1-|z|^2)^2\dd x\le\mathscr J_n(z)-\mathscr J_n(Rz)\le0.
\]
The integrand is strictly positive where $|z|>1$; hence this set has measure zero.

\emph{4. Ambient variations and iteration.}
The bound $|z^n|\le1$ is a consequence of minimality, not a constraint on the admissible directions. For any bounded $\eta\in\V_0$,
\[
 z^n+\theta\eta\in\mathcal C\quad(\theta\in\R),
\]
because $\eta$ has zero prescribed data and belongs to $L^4(\Om)$. Lemma~\ref{lem:variation-detailed} therefore gives the ambient Euler identity
\[
 0=\left.\frac{\dd}{\dd\theta}\mathscr J_n(z^n+\theta\eta)\right|_{\theta=0}=\frac1h(z^n-b,\eta)_{\Hh}+\E_\varepsilon'(z^n)[\eta].
\]
Finally, $z^0=u_0$ is sphere-valued and $\E_\varepsilon(u_0)=\E(u_0)=E_0$. Steps~1--3 apply inductively, and comparison with $b=z^{n-1}$ gives, for every $n\ge1$,
\begin{gather*}
 z^n\in\mathcal C,\qquad |z^n|\le1,\\ \E_\varepsilon(z^n)+\frac1{2h}\|z^n-z^{n-1}\|_{\Hh}^2\le\E_\varepsilon(z^{n-1})\le E_0.\qedhere
\end{gather*}
\end{proof}

\subsection{The discrete dissipation estimate}\label{subsec:GL-sharp}
Put $G_\varepsilon(z)=(1-|z|^2)^2/(4\varepsilon^2)$. Its derivatives satisfy
\[
 D_zG_\varepsilon(z)=\varepsilon^{-2}(|z|^2-1)z,\quad D_z^2G_\varepsilon(z)=\varepsilon^{-2}\bigl((|z|^2-1)I+2z\otimes z\bigr)\ge-\varepsilon^{-2}I.
\]
For bounded $a,b\in\V_g$, put $d=b-a\in\V_0$. The local quadratic identity and convexity of $z\mapsto|z|^p$ give
\[
\begin{aligned}
 \Ep(b)-\Ep(a)-\Ep'(a)[d]=\frac12\Aform(d,d)+\frac1{2p}\iint_{Q_\Om}K\bigl(|\delta b|^p-|\delta a|^p-p J_p(\delta a)\cdot\delta d\bigr)\dd x\dd y\ge0.
\end{aligned}
\]
For $F_\varepsilon(x,z)=U(x,z)+G_\varepsilon(z)$, Taylor's integral remainder at almost every $x$ is
\[
\begin{aligned}
 F_\varepsilon(x,a+d)-F_\varepsilon(x,a)-D_zF_\varepsilon(x,a)\cdot d=\int_0^1(1-r)\,d\cdot D_z^2F_\varepsilon(x,a+rd)d\dd r\ge-\frac{C_U+\varepsilon^{-2}}2|d|^2.
\end{aligned}
\]
Integrating over $\Om$ and combining the two estimates yields
\begin{equation}\label{eq:semiconvex}
 \E_\varepsilon(b)\ge\E_\varepsilon(a)+\E_\varepsilon'(a)[b-a]-\frac{C_U+\varepsilon^{-2}}2\|b-a\|_2^2
\end{equation}
for bounded $a,b\in\V_g$. In particular, $b-a$ has zero prescribed data.

At $z^n$, the ambient Euler equation is
\begin{align}\label{ambient-Euler-equation}
 0={}&\left(\frac{z^n-z^{n-1}}h,\eta\right)_{\Hh}+\Ep'(z^n)[\eta]+\int_\Om D_zU(x,z^n)\cdot\eta\dd x+\varepsilon^{-2}\int_\Om(|z^n|^2-1)z^n\cdot\eta\dd x
\end{align}
for every $\eta\in\V_0$ with $\eta|_\Om\in L^4(\Om)$. The differentiability on this ambient Banach space is proved in Lemma~\ref{lem:variation-detailed}. In particular, $\eta=z^{n-1}-z^n$ belongs to $\V_0$ because consecutive iterates have the same prescribed data. With $d_n=z^n-z^{n-1}$, this gives
\[
 \E_\varepsilon'(z^n)[-d_n]=h^{-1}\|d_n\|_{\Hh}^2.
\]
Apply \eqref{eq:semiconvex} with $a=z^n$, $b=z^{n-1}$ and use $\|d_n\|_2^2\le w_*^{-1}\|d_n\|_{\Hh}^2$. Writing
\begin{equation}\label{eq:Kepsilon}
 K_\varepsilon=\frac{C_U+\varepsilon^{-2}}{w_*},\quad c_{h,\varepsilon}=1-\frac{hK_\varepsilon}{2},
\end{equation}
we obtain
\[
 \E_\varepsilon(z^{n-1})-\E_\varepsilon(z^n)\ge\left(\frac1h-\frac{K_\varepsilon}{2}\right)\|d_n\|_{\Hh}^2=c_{h,\varepsilon}h\left\|\frac{d_n}{h}\right\|_{\Hh}^2.
\]
Summing and using $\E_\varepsilon(u_0)=\E(u_0)$ yields
\begin{equation}\label{eq:GL-discrete-full}
\E_\varepsilon(z^m)+c_{h,\varepsilon}\sum_{n=1}^m h\left\|\frac{z^n-z^{n-1}}h\right\|_{\Hh}^2\le\E(u_0).
\end{equation}
Comparison with $z^{n-1}$ also gives monotonicity of the discrete energy for every $h,\varepsilon>0$. 

\subsection{Joint limit and full dissipation}\label{subsec:GL-limit}
\begin{proof}[Completion of the proof of Theorem~\ref{thm:GL}]
Choose $\varepsilon=\varepsilon(h)$ along a sequence satisfying
\begin{equation}\label{eq:scale-separation}
 h\to0,\qquad\varepsilon\to0,\quad\frac h{\varepsilon^2}\to0;\quad\text{for example }\varepsilon=h^{1/4}.
\end{equation}
Set $c_h=c_{h,\varepsilon(h)}$. Then $c_h\to1$, and after discarding finitely many terms we have $c_h\ge1/2$. Fix a finite horizon $T$.

\textit{Step 1: compactness.}
For each $h$ use the iterates of \eqref{eq:GL-step} with $\varepsilon=\varepsilon(h)$, and let $z_h$ and $\widetilde z_h$ be their right-endpoint constant and affine
interpolants as in Lemma~\ref{lem:time-compactness}. Ball invariance and \eqref{eq:GL-discrete-full} give
\[
 \sup_n\Ep(z^n)\le E_0,\quad\sum_{n=1}^{\lceil T/h\rceil}\frac{\|z^n-z^{n-1}\|_{\Hh}^2}{h}\le\frac{E_0}{c_h}\le2E_0.
\]
The sum includes the entire last cell meeting $[0,T]$. Thus Lemma~\ref{lem:time-compactness} applies with $C_*=E_0$ and $D_T=2E_0$. Along a common subsequence on all finite horizons,
\[
 \begin{gathered}
 \widetilde z_h\longrightarrow u\quad\text{in }C([0,T];\Hh),\quad
 \sup_{t\le T}\|z_h(t)-u(t)\|_{\Hh}\longrightarrow0,\\\partial_t\widetilde z_h\rightharpoonup u_t\quad\text{in }L^2(0,T;\Hh).
 \end{gathered}
\]
The limit belongs to $\mathcal K_{E_0}$ at every time, attains $u(0)=u_0$, and has all the interior and affine regularity stated in Lemma~\ref{lem:time-compactness}. In particular, the fixed exterior values and the boundary trace are preserved. Lemma~\ref{lem:time-compactness} gives almost-everywhere convergence on $\R^d\times(0,T)$ and weak convergence of $z_h-u_0$ and $\widetilde z_h-u_0$ in $L^q(0,T;\V_0)$ for every $1<q<\infty$. Both interaction differences therefore converge weakly to $\delta u$ in $L^p((0,T)\times Q_\Om,K\dd t\dd x\dd y)$. We also retain the sharper bounds
\[
 \int_0^T\|\partial_t\widetilde z_h\|_{\Hh}^2\dd t\le\frac{E_0}{c_h},\quad\sup_{t\le T}\|z_h(t)-\widetilde z_h(t)\|_{\Hh}^2\le\frac{hE_0}{c_h}.
\]

\textit{Step 2: the sphere constraint and initial data.}
Step~1 gives only $|u(t)|\le1$. Since the discrete minimization is ambient, sphere-valuedness must be recovered from the penalty, not inherited from the minimizing class. Write $\varepsilon=\varepsilon(h)$ and set
\[
 \mathcal P_h(t):=\frac{1}{4\varepsilon(h)^2}\|1-|z_h(t)|^2\|_{L^2(\Om)}^2.
\]
Nonnegativity of all terms in $\E_\varepsilon$ and \eqref{eq:GL-discrete-full} give $0\le\mathcal P_h(t)\le E_0$ for every $t\ge0$. Consequently,
\begin{equation*}
 \sup_{t\ge0}\|1-|z_h(t)|^2\|_{L^2(\Om)}\le2\varepsilon E_0^{1/2}.
\end{equation*}
On the unit ball, $\bigl||a|^2-|b|^2\bigr|\le2|a-b|$. Uniform kinetic convergence therefore implies
\[
 \sup_{t\le T}\|1-|u(t)|^2\|_2\le2\varepsilon E_0^{1/2}+2w_*^{-1/2}\sup_{t\le T}\|z_h(t)-u(t)\|_{\Hh}
 \longrightarrow0.
\]
Thus $|u(t)|=1$ almost everywhere in space for every $t$, not merely for almost every time. Together with Step~1 this gives $u(t)\in\mathcal A$ at all times, with the prescribed initial, exterior, and boundary trace data.

\textit{Step 3: the angular weak equation.}
For $B\in C_c^\infty(\Om;\so(m))$, extended by zero, the product estimates and skew symmetry give
\[
 \begin{gathered}
 Bz^n\in\V_0\cap L^\infty(\Om;\R^m),\quad\|Bz^n\|_\infty\le\|B\|_\infty,\\ Bz^n=0\text{ on }\Om^c,\quad\operatorname{tr}(Bz^n)=0,\\
 B^T=-B\quad\Longrightarrow\quad z^n\cdot Bz^n=0\quad\Longrightarrow\quad
 D_zG_\varepsilon(z^n)\cdot Bz^n=0.
 \end{gathered}
\]
The ambient Euler equation \eqref{ambient-Euler-equation} therefore yields
\begin{equation}\label{eq:GL-angular}
 \mathscr L_n(B):=\left(\frac{z^n-z^{n-1}}h,Bz^n\right)_{\Hh}+\Ep'(z^n)[Bz^n]+\int_\Om D_zU(x,z^n)\cdot Bz^n\dd x=0.
\end{equation}
Let $I_n=((n-1)h,nh]$, as in Lemma~\ref{lem:time-compactness}. For $B\in C_c^\infty(\Om\times(0,T);\so(m))$, extend $B$ by zero in space and time and set
\[
 \begin{gathered}
 B_n=\frac1h\int_{I_n}B(t)\dd t=\frac1h\int_{I_n\cap(0,T)}B(t)\dd t\in C_c^\infty(\Om;\so(m)),\\
 [B(t)]_{K,p}\le C\|B(t)\|_{C^1(\R^d)}\quad\text{(Lemma~\ref{lem:cancellation}).}
 \end{gathered}
\]
By \eqref{eq:nonlocal-cancel} and H\"older's inequality,
\[
\begin{aligned}
 &\int_{I_n}\!\iint_{Q_\Om}K\left|J_p(\delta z^n)\cdot\delta(B(t)z^n)\right|\dd x\dd y\dd t\le [z^n]_{K,p}^{p-1}\int_{I_n}[B(t)]_{K,p}\dd t<\infty.
\end{aligned}
\]
The other cell pairings are integrable by H\"older's inequality. Fubini and linearity in $B$ give the exact identity
\[
\begin{aligned}
 0&=\sum_{n=1}^{\lceil T/h\rceil}h\mathscr L_n(B_n)=\sum_{n=1}^{\lceil T/h\rceil}\int_{I_n\cap(0,T)}\mathscr L_n(B(t))\dd t\\
  &=\int_0^T(\partial_t\widetilde z_h,Bz_h)_{\Hh}\dd t+\int_0^T\Ep'(z_h)[Bz_h]\dd t+\int_0^T\!\int_\Om D_zU(x,z_h)\cdot Bz_h\dd x\dd t.
\end{aligned}
\]
By Step~1,
\[
\begin{gathered}
 \partial_t\widetilde z_h\rightharpoonup u_t\quad\text{in }L^2(0,T;\Hh),\\
 \|Bz_h-Bu\|_{L^2(0,T;\Hh)}\le T^{1/2}\|B\|_\infty\sup_{t\le T}\|z_h(t)-u(t)\|_{\Hh}\longrightarrow0,\\
 \int_0^T(\partial_t\widetilde z_h,Bz_h)_{\Hh}\dd t\longrightarrow\int_0^T(u_t,Bu)_{\Hh}\dd t.
\end{gathered}
\]
Proposition~\ref{prop:angular-cont}, applied with potential $U$, gives
\[
\begin{aligned}
 \int_0^T\Ep'(z_h)[Bz_h]\dd t&\longrightarrow\int_0^T\Ep'(u)[Bu]\dd t,\\
 \int_0^T\!\int_\Om D_zU(x,z_h)\cdot Bz_h\dd x\dd t&\longrightarrow\int_0^T\!\int_\Om D_zU(x,u)\cdot Bu\dd x\dd t.
\end{aligned}
\]
By Step~2 and Lemma~\ref{lem:extension},
\[
 |u|=1,\quad u\cdot Bu=0\quad\Longrightarrow\quad D_zU(x,u)\cdot Bu=D_zW(x,u)\cdot Bu.
\]
Consequently,
\[
\begin{aligned}
 0&=\int_0^T(u_t,Bu)_{\Hh}\dd t+\int_0^T\Ep'(u)[Bu]\dd t+\int_0^T\!\int_\Om D_zW(x,u)\cdot Bu\dd x\dd t\\
  &=\int_0^T(u_t,Bu)_{\Hh}\dd t+\int_0^T\E'(u)[Bu]\dd t,
\end{aligned}
\]
which is \eqref{eq:weak-general}. Together with Steps~1--2, this proves that $u$ is a variational weak solution.

\textit{Step 4: full dissipation and global existence.}
Along the common sequence of Lemma~\ref{lem:time-compactness}, fix $0<t\le T<\infty$ and set
\[
\begin{gathered}
 m_h=\lceil t/h\rceil,\quad t\le m_hh<t+h,\qquad z_h(t)=z^{m_h},\\
 \mathcal F_h(t)=\Ep(z_h(t))+\int_\Om U(x,z_h(t))\dd x,\\
 D_h(t)=\int_0^t\|\partial_t\widetilde z_h\|_{\Hh}^2\dd\tau,\quad D(t)=\int_0^t\|u_\tau\|_{\Hh}^2\dd\tau.
\end{gathered}
\]
Since $c_h>0$ and $\mathcal F_h,\mathcal P_h,D_h\ge0$, \eqref{eq:GL-discrete-full} gives
\[
\begin{aligned}
 \mathcal F_h(t)+c_hD_h(t)&\le \mathcal F_h(t)+\mathcal P_h(t)+c_h\int_0^{m_hh}\|\partial_t\widetilde z_h\|_{\Hh}^2\dd\tau\\
 &=\E_{\varepsilon(h)}(z^{m_h})+c_h\sum_{n=1}^{m_h}\frac{\|z^n-z^{n-1}\|_{\Hh}^2}{h}
 \le E_0.
\end{aligned}
\]
By Steps~1--2, Lemma~\ref{lem:basic-analysis}, and \eqref{eq:potential-Lipschitz},
\[
\begin{gathered}
 z_h(t)\longrightarrow u(t)\quad\text{in }\Hh,\quad\Ep(u(t))\le\liminf_{h\to0}\Ep(z_h(t)),\\
 \left|\int_\Om\bigl[U(x,z_h(t))-W(x,u(t))\bigr]\dd x\right|\le C\|z_h(t)-u(t)\|_{\Hh}\longrightarrow0,\\
 \E(u(t))\le\liminf_{h\to0}\mathcal F_h(t)\le\liminf_{h\to0}\E_{\varepsilon(h)}(z_h(t)).
\end{gathered}
\]
For $\phi\in L^2(0,t;\Hh)$, let $\bar\phi\in L^2(0,T;\Hh)$ be its zero extension. Step~1 gives
\[
 \int_0^t(\partial_t\widetilde z_h-u_t,\phi)_{\Hh}\dd\tau=\int_0^T(\partial_t\widetilde z_h-u_t,\bar\phi)_{\Hh}\dd\tau\longrightarrow0.
\]
Hence the kinetic weak limit restricts to every $(0,t)$ along the same sequence. Since $c_h\to1$,
\[
\begin{gathered}
 \partial_t\widetilde z_h\rightharpoonup u_t\quad\text{in }L^2(0,t;\Hh),\quad 0\le D_h(t)\le E_0/c_h,\\
 |(c_h-1)D_h(t)|\le |c_h-1|\frac{E_0}{c_h}\longrightarrow0,\\
 D(t)\le\liminf_{h\to0}D_h(t)=\liminf_{h\to0}c_hD_h(t).
\end{gathered}
\]
Consequently,
\[
\begin{aligned}
 \E(u(t))+D(t)&\le\liminf_{h\to0}\mathcal F_h(t)+\liminf_{h\to0}c_hD_h(t)\le\liminf_{h\to0}\bigl(\mathcal F_h(t)+c_hD_h(t)\bigr)
 \le E_0.
\end{aligned}
\]
This proves \eqref{eq:energy-full} for every fixed $t\in(0,T]$. The subsequence was chosen to converge uniformly on every finite horizon; for each $t$, the weak convergence of the time derivatives restricts to $(0,t)$ by zero extension. 

The diagonal limit in Lemma~\ref{lem:time-compactness} is global. Since $\E\ge0$,
\[
\begin{gathered}
 u(0)=u_0,\qquad \E(u(0))+D(0)=E_0,\quad\int_0^\infty\|u_t\|_{\Hh}^2\dd t=\lim_{k\to\infty}D(k)\le E_0.
\end{gathered}
\]
Since $u\in H^1(0,T;\Hh)$, its continuous representative satisfies the Bochner fundamental theorem. For $0\le s<t\le T$, the integral triangle inequality and Cauchy--Schwarz give
\[
\begin{aligned}
 \|u(t)-u(s)\|_{\Hh}&=\left\|\int_s^t u_\tau\dd\tau\right\|_{\Hh}\le |t-s|^{1/2}\left(\int_s^t\|u_\tau\|_{\Hh}^2\dd\tau\right)^{1/2}\le E_0^{1/2}|t-s|^{1/2}.
\end{aligned}
\]
This proves \eqref{eq:time-holder}; together with Steps 1-3, it completes the proof of Theorem~\ref{thm:GL}. 
\end{proof}

\section{Applications to SMHF and fractional flows}\label{sec:examples}
We first express SMHF in stereographic coordinates and state its purely local Dirichlet realization. We then state global weak existence and full dissipation for purely fractional flows with fixed exterior data.

\subsection{SMHF in stereographic coordinates}\label{subsec:stereo-models}
The \emph{skyrmionic map heat flow} (SMHF) of Gustafson--Meinert--Melcher \cite{GMM} is the negative $L^2(\Sph^2,\dd\sigma)$ gradient flow of the easy-normal energy: for $m:\Sph^2\to\Sph^2$, $\nu(\omega)=\omega$, and $\kappa\ge0$,
\[
\begin{aligned}
 E_\kappa^{\rm sph}(m)&=\frac12\int_{\Sph^2}\left[|\nabla_{\Sph^2}m|^2+\kappa\bigl(1-(m\cdot\nu)^2\bigr)\right]\dd\sigma,\\
 m_t&=\Delta_{\Sph^2}m+|\nabla_{\Sph^2}m|^2m+\kappa(m\cdot\nu)P_m\nu.
\end{aligned}
\]
This flow describes the damping part of the Landau--Lifshitz--Gilbert equation, without precession. We first express it on a bounded coordinate domain, keeping the induced kinetic weight.

Let $\Om\subset\R^2$ be a bounded smooth domain and set
\begin{equation}\label{eq:Phi-stereo}
 \Phi(x)=\frac{(2x_1,2x_2,1-|x|^2)}{1+|x|^2},\quad\lambda(x)=\frac2{1+|x|^2}.
\end{equation}
For $\Sigma=\Phi(\Om)$ and $u=m\circ\Phi$,
\[
 g_{ij}=\partial_i\Phi\cdot\partial_j\Phi=\lambda^2\delta_{ij},\quad\dd\sigma=\lambda^2\dd x.
\]
The spherical energy restricted to $\Sigma$ becomes
\begin{equation}\label{eq:stereo-energy}
 \E_\kappa(u)=\frac12\int_\Om\left[|\nabla u|^2+\kappa\lambda^2\bigl(1-(u\cdot\Phi)^2\bigr)\right]\dd x,
\end{equation}
whereas the kinetic metric transforms as
\[
 \int_\Sigma|m_t|^2\dd\sigma=\int_\Om\lambda^2|u_t|^2\dd x.
\]
These identities extend to Sobolev maps by componentwise approximation and change of variables. Thus the SMHF equation in these coordinates is
\begin{equation}\tag{SMHF}\label{eq:SMHF-stereo}
 u_t=\lambda^{-2}\bigl(\Delta u+|\nabla u|^2u\bigr)+\kappa(u\cdot\Phi)P_u\Phi.
\end{equation}

The corresponding purely local coefficients are
\[
 A=I,\qquad w=\lambda^2,\qquad q=\kappa\lambda^2,\qquad W(x,z)=\tfrac12q(x)\bigl(1-(z\cdot\Phi(x))^2\bigr).
\]
The coefficient assumptions follow from
\[
 \Om\subset B_R(0)\quad\Longrightarrow\quad\frac4{(1+R^2)^2}\le w\le4,\quad |\Phi|=1,\qquad 0\le q\le4\kappa.
\]
For this potential, the extension \eqref{eq:anisotropy-extension} has $C_U=0$.

\paragraph{Angular formulation.}
For $0<T<\infty$, set $\Om_T=\Om\times(0,T)$. The angular weak form of \eqref{eq:SMHF-stereo} reads
\begin{equation}\tag{SMHF$_{\rm ang}$}\label{eq:SMHF-angular}
\begin{aligned}
 0={}&\int_{\Om_T}\left[\lambda^2u_t\cdot Bu +\sum_{i=1}^2\partial_i u\cdot(\partial_i B)u\right]\dd x\dd t-\kappa\int_{\Om_T}\lambda^2(u\cdot\Phi)\Phi\cdot Bu\dd x\dd t,
\end{aligned}
\end{equation}
for every $B\in C_c^\infty(\Om_T;\so(3))$. Indeed, $D_zW(x,u)=-\kappa\lambda^2(u\cdot\Phi)\Phi$, and $B^T=-B$ gives
\[
\begin{gathered}
 u\cdot Bu=0,\quad (P_u\Phi)\cdot Bu=\Phi\cdot Bu, \quad \sum_{i=1}^2\partial_iu\cdot\partial_i(Bu)=\sum_{i=1}^2\partial_i u\cdot(\partial_i B)u,
\end{gathered}
\]
since $\partial_i u\cdot B\partial_i u=0$ for each $i$. All pairings are well-defined for sphere-valued $u\in H^1(0,T;\Hh)\cap L^\infty(0,T;H^1(\Om;\R^3))$ with $w=\lambda^2$.

We now state the required purely local result. In contrast to Theorem~\ref{thm:GL}, its affine class is $u_0+H^1_0(\Om;\R^m)$, with no nonlocal interaction or exterior datum. The construction of Section~\ref{sec:GL} applies in this local class: Rellich compactness is sufficient, and only the local angular cancellation is needed. The radial projection, penalty recovery,
and discrete semiconvexity estimate are unchanged. Bounded local energy tests follow from the $L^2/H^1$ part of the density construction in Lemma~\ref{lem:mixed-density-detailed}. The details are omitted.

\begin{proposition}[The purely local realization]\label{prop:dirichlet}
Retain the domain, weight, uniformly elliptic local form, and potential of Section~\ref{sec:setting}, and omit the nonlocal term and exterior data. Set
\[
 \E_{\rm loc}(v)=\tfrac12\Aform(v,v)+\int_\Om W(x,v)\dd x.
\]
For $u_0\in H^1(\Om;\Sph^{m-1})$ and $g_\partial=\operatorname{tr}u_0$, the penalized construction gives a global weak solution satisfying, for every finite $T$,
\[
 u\in H^1(0,T;\Hh)\cap L^\infty(0,T;H^1(\Om;\R^m)),\quad u(t)-u_0\in H^1_0(\Om;\R^m)\quad(t\ge0).
\]
Its continuous kinetic representative satisfies $u(0)=u_0$ and $|u(t)|=1$ almost everywhere at every time. Its angular equation is
\[
 \int_0^T\left[(u_t,Bu)_{\Hh}+\Aform(u,Bu)+\int_\Om D_zW(x,u)\cdot Bu\dd x\right]\dd t=0
\]
for every bounded $B\in L^2(0,T;H^1_0(\Om;\so(m)))$ with compact support in time. The solution satisfies
\[
 \E_{\rm loc}(u(t))+\int_0^t\|u_\tau\|_{\Hh}^2\dd\tau\le\E_{\rm loc}(u_0),\quad t\ge0,
\]
and
\[
 \|u(t)-u(s)\|_{\Hh}\le\sqrt{\E_{\rm loc}(u_0)}\,|t-s|^{1/2},\quad s,t\ge0.
\]
\end{proposition}

For the coefficients above, Proposition~\ref{prop:dirichlet} gives, for every $u_0\in H^1(\Om;\Sph^2)$ with $g_\partial=\operatorname{tr}u_0$, a global variational weak solution of \eqref{eq:SMHF-stereo}. Its angular identity is \eqref{eq:SMHF-angular}, valid also for every bounded $B\in L^2(0,T;H^1_0(\Om;\so(3)))$ with compact temporal support. The solution has the regularity stated in the proposition and
\[
 u(0)=u_0,\qquad |u(t)|=1\ \text{a.e.},\qquad u(t)-u_0\in H^1_0(\Om;\R^3)\quad(t\ge0).
\]
Its full dissipation inequality is
\[
 \E_\kappa(u(t))+\int_0^t\!\int_\Om\lambda^2(x)|u_\tau|^2\dd x\dd\tau\le\E_\kappa(u_0),\qquad t\ge0.
\]

\subsection{Fractional flows}\label{subsec:nonlocal-models}
We next consider the purely fractional counterpart of the mixed flow. In this subsection, the local energy and potential are omitted, and the kinetic metric is the unweighted $L^2(\Om)$ metric. For $0<s<1$ and $1<p<\infty$, set
\[
\begin{gathered}
 \Aform=0,\quad w=1,\quad W=0,\quad K(x,y)=\frac2{|x-y|^{d+sp}}\quad\text{ on }Q_\Om,\\ \E_{s,p}(v)=\frac1{2p}[v]_{K,p}^p=\frac1p\iint_{Q_\Om}\frac{|\delta v|^p}{|x-y|^{d+sp}}\dd x\dd y.
\end{gathered}
\]
The exterior values remain fixed, but no independent boundary trace is prescribed. The corresponding zero-data space is
\[
\begin{aligned}
 X_{s,p}=\{\eta:\;&\eta=0\text{ on }\Om^c,\quad\eta|_\Om\in L^2(\Om;\R^m),\quad[\eta]_{K,p}<\infty\},\quad\|\eta\|_{X_{s,p}}={}&\|\eta\|_{L^2(\Om)}+[\eta]_{K,p}.
\end{aligned}
\]
All interaction seminorms in this subsection use the kernel displayed above and the full set $Q_\Om$. Unlike $\V_0$, the space $X_{s,p}$ has no spatial $H^1$ requirement. Theorem~\ref{thm:GL} therefore does not apply directly: we repeat its penalized construction in $X_{s,p}$, using fractional compactness in place of any local gradient estimate.

\begin{proposition}[Purely fractional flow with fixed exterior data]
\label{prop:pure-fractional}
Let $\Om\subset\R^d$ be bounded and smooth, $0<s<1$, $1<p<\infty$, and $m\ge2$. For a measurable, time-independent datum $g_{\rm ext}:\Om^c\to\Sph^{m-1}$, suppose
\[
 u_0:\R^d\to\Sph^{m-1},\quad u_0=g_{\rm ext}\text{ on }\Om^c,\quad \E_{s,p}(u_0)<\infty.
\]
There is a global solution in the following purely fractional variational sense. For every finite $T$,
\[
\begin{gathered}
 u|_\Om\in H^1(0,T;L^2(\Om;\R^m))\cap L^\infty(0,T;W^{s,p}(\Om;\R^m)),\\ u-u_0\in C([0,T];(X_{s,p})_{\rm weak})\cap L^\infty(0,T;X_{s,p}).
\end{gathered}
\]
Its continuous interior $L^2$ representative attains $u(0)=u_0$; with the prescribed exterior part attached, it is sphere-valued and satisfies $u(t)=g_{\rm ext}$ on $\Om^c$ at every time. For every $B\in C_c^\infty(\Om\times(0,T);\so(m))$, extended by zero,
\[
\begin{aligned}
 0={}&\int_0^T\!\int_\Om u_t\cdot Bu\dd x\dd t+\int_0^T\!\iint_{Q_\Om}\frac{J_p(\delta u)\cdot\delta(Bu)}{|x-y|^{d+sp}}\dd x\dd y\dd t.
\end{aligned}
\]
Moreover,
\[
\begin{aligned}
 &\E_{s,p}(u(t))+\int_0^t\|u_\tau\|_{L^2(\Om)}^2\dd\tau\le\E_{s,p}(u_0), \quad t\ge0,\\
 &\|u(t)-u(r)\|_{L^2(\Om)}\le\E_{s,p}(u_0)^{1/2}|t-r|^{1/2}, \quad r,t\ge0.
\end{aligned}
\]
\end{proposition}
Compared with Section~\ref{sec:setting}, the interior space $\V$ becomes $L^2(\Om;\R^m)\cap W^{s,p}(\Om;\R^m)$, the zero-data space $\V_0$ is replaced by $X_{s,p}$, and the kinetic space is $L^2(\Om;\R^m)$. The affine and penalized classes are consequently $u_0+X_{s,p}$ and $(u_0+X_{s,p})\cap L^4(\Om)$, respectively. The proof repeats the penalized construction of Section~\ref{sec:GL} in these spaces, with the local and potential terms omitted, and is not reproduced.

The construction in Section~\ref{sec:GL} shares with Schikorra--Sire--Wang (SSW) \cite[Sections~2--4]{SSW} the use of minimizing movements, bounded-target compactness, and angular cancellation. Lemma~\ref{lem:flux} adapts their difference-flux compactness \cite[Lemma~2.2]{SSW} to the kernel measure on $Q_\Om\times(0,T)$; the local term is handled by \eqref{eq:local-cancel}.

SSW minimize over sphere-valued maps, whereas \eqref{eq:GL-step} uses an ambient penalized class. Radial projection bounds our iterates in the unit ball, and the penalty recovers unit length in the limit while its radial force cancels under angular testing. In both schemes, comparison with the previous iterate gives a dissipation coefficient $1/2$. The ambient class additionally admits the difference $z^{n-1}-z^n$ as an Euler test; semiconvexity yields
\[
 c_{h,\varepsilon}=1-\frac{h(C_U+\varepsilon^{-2})}{2w_*}\longrightarrow1 \quad\text{as }h,\varepsilon\to0,\quad h/\varepsilon^2\to0.
\]
Step~4 of Section~\ref{subsec:GL-limit} gives \eqref{eq:energy-full} by lower semicontinuity.

SSW treat the full range $0<s<1$, $1<p<\infty$ for their regional energy. They also note that an exterior-data variant can be formulated by passing to a whole-space problem \cite[Section~1]{SSW}; they do not prove the specific mixed $Q_\Om$ realization considered here. In our setting, the full $Q_\Om$ interaction, fixed exterior values, and local boundary trace are built into $\V_g=u_0+\V_0$ from the outset. The weighted kinetic metric, local quadratic term, and potential are treated within this fixed-data construction. Thus the distinction is the fixed-data mixed framework and the ambient dissipation argument.

\appendix
\section{Supplementary proofs}\label{app:proof-supplement}
The auxiliary results below are independent of the existence theorem. We state the standard Lemmas~\ref{lem:weak-spatial-continuity} and~\ref{lem:mixed-density-detailed} without proof. We retain the mixed setting of Section~\ref{sec:setting}, including the local gradient and fixed-trace conditions throughout.

\subsection{The mixed Banach space and weak continuity}
\begin{lemma}[Weak spatial continuity and measurability]\label{lem:weak-spatial-continuity}
The space $\V$ in \eqref{eq:V} is a separable reflexive Banach space, and its inclusion into $\Hh$ is continuous and injective. More generally, let $Y$ be a separable reflexive Banach space with a continuous linear injection $i:Y\hookrightarrow\Hh$. Identify $Y$ with its image under $i$, and fix $0<T<\infty$.

\smallskip
\noindent\textup{(i)} \textbf{Weak continuity.}
Suppose $v\in C([0,T];\Hh)$, with
\[
 v(t)\in Y\quad\text{for every }t\in[0,T],\quad M:=\sup_{0\le t\le T}\|v(t)\|_Y<\infty.
\]
Then
\[
 v\in C([0,T];Y_{\rm weak})\cap L^\infty(0,T;Y),\quad\|v\|_{L^\infty(0,T;Y)}\le M.
\]
Here weak $Y$ continuity means that $t\mapsto\ell(v(t))$ is continuous for every $\ell\in Y^*$.

\smallskip
\noindent\textup{(ii)} \textbf{Measurability.}
Suppose $v:(0,T)\to\Hh$ is strongly measurable and, for some $M<\infty$,
\[
 v(t)\in Y,\quad \|v(t)\|_Y\le M\quad\text{for almost every }t\in(0,T).
\]
Then $v$ is strongly $Y$ measurable, up to modification on a null set, and
\[
 v\in L^\infty(0,T;Y),\quad \|v\|_{L^\infty(0,T;Y)}\le M.
\]
Both assertions apply to $Y=\V$ and, by Lemma~\ref{lem:exterior-affine-detailed}, to $Y=\V_0$.
\end{lemma}

\subsection{Simultaneous bounded approximation in the energy norms}
For later use, fix a single componentwise Sobolev extension operator $E$ on the smooth domain $\Om$. Its values are supported in a fixed compact set $K_0\Subset\R^d$, and
\[
\begin{gathered}
 (Eq)|_\Om=q,\quad \operatorname{supp}Eq\subset K_0,\\ \|Eq\|_{Z(\R^d)}\le C_Z\|q\|_{Z(\Om)}, \quad Z=L^2,H^1,W^{s,p},L^\infty.
\end{gathered}
\]
See \cite[Section~5]{DNPV} for the extension construction. This extension need not vanish outside $\Om$; below, a tilde denotes extension by zero.

\begin{lemma}[Simultaneous bounded density]
\label{lem:mixed-density-detailed}
Let $\Om$ be bounded and smooth, and let $0<T<\infty$. For $D=\Om$ or $\R^d$, write
\[
\begin{aligned}
 \mathscr Y_T(D)
   &=L^2(0,T;H^1(D))\cap L^p(0,T;W^{s,p}(D)),\\ \|f\|_{\mathscr Y_T(D)} &=\|f\|_{L^2(0,T;H^1(D))}+\|f\|_{L^p(0,T;W^{s,p}(D))}.
\end{aligned}
\]
Suppose the vector- or matrix-valued field $f$ satisfies
\[
 f\in\mathscr Y_T(\Om)\cap L^\infty(\Om\times(0,T)),\quad\operatorname{supp}_t f \Subset(0,T).
\]

\smallskip
\noindent\textup{(i)} \textbf{Approximation on $\Om$.}
There is a sequence $f_j\in C_c^\infty(\R^d\times(0,T))$ such that
\[
\begin{gathered}
 \|f_j|_\Om-f\|_{\mathscr Y_T(\Om)}\longrightarrow0,\quad f_j|_\Om\longrightarrow f\quad\text{a.e. on }\Om\times(0,T),\\
 \sup_j\|f_j\|_{L^\infty(\R^d\times(0,T))}\le C\|f\|_{L^\infty(\Om\times(0,T))}.
\end{gathered}
\]

\smallskip
\noindent\textup{(ii)} \textbf{Approximation with interior support.}
Let $\widetilde f$ equal $f$ on $\Om\times(0,T)$ and zero on $\Om^c\times(0,T)$. If, in addition,
\[
 \widetilde f\in\mathscr Y_T(\R^d),
\]
then the approximating functions may be chosen in $C_c^\infty(\Om\times(0,T))$, with zero extensions satisfying
\[
\begin{gathered}
 \|\widetilde f_j-\widetilde f\|_{\mathscr Y_T(\R^d)}\longrightarrow0,\quad \widetilde f_j\longrightarrow\widetilde f\quad\text{a.e. on }\R^d\times(0,T),\\
 \sup_j\|\widetilde f_j\|_{L^\infty(\R^d\times(0,T))}\le C\|f\|_{L^\infty(\Om\times(0,T))}.
\end{gathered}
\]
In each part, $C$ is independent of $f$ and $j$. If $f^T=-f$, the approximating functions can be chosen skew-symmetric in either part. Without the boundedness assumption on $f$, the same norm and a.e.\ convergence hold, but no uniform $L^\infty$ bound is asserted.
\end{lemma}

\subsection{Variations and the variational operator}\label{subsec:variations}
\begin{lemma}[Variations in the energy topology]\label{lem:variation-detailed}
On $Q_\Om\setminus\{x=y\}$, let $\dd\nu=K(x,y)\dd x\dd y$. Define $\Psi_p(a)=(2p)^{-1}\int|a|^p\dd\nu$. Then
\[
 \Psi_p\in C^1(L^p(\nu);\R),\quad D\Psi_p(a)[b]=\frac12\int J_p(a)\cdot b\dd\nu.
\]
For $v\in\V_g\cap L^\infty(\R^d)$ and $B\in C_c^\infty(\Om;\so(m))$, extended by zero,
\[
 \begin{gathered}
 v_\theta=e^{\theta B}v\in\V_g,\quad\frac{v_\theta-v}{\theta}\to Bv\quad\text{in }\V_0,\\
 \left.\frac\dd{\dd\theta}\Ep(v_\theta)\right|_{\theta=0}=\Ep'(v)[Bv].
 \end{gathered}
\]
If $|v|\le1$, also
\[
 \left.\frac\dd{\dd\theta}\int_\Om W(x,v_\theta)\dd x\right|_{\theta=0}=\int_\Om D_zW(x,v)\cdot Bv\dd x.
\]
At each penalized step, every bounded $\eta\in\V_0$ is a two-sided ambient direction, with zero exterior values and zero boundary trace.
\end{lemma}
\begin{proof}
\emph{The power functional.} Put $p'=p/(p-1)$. The pointwise bounds are
\[
 |J_p(a)-J_p(b)|\le\begin{cases}
 C_p|a-b|^{p-1},&1<p\le2,\\
 C_p(|a|+|b|)^{p-2}|a-b|,&p\ge2.
 \end{cases}
\]
Indeed, for $1<p<2$, $M=\max\{|a|,|b|\}$ and $r=|a-b|>0$,
\[
\begin{aligned}
 r\ge M/2&\ \Longrightarrow\ |J_p(a)-J_p(b)|\le2M^{p-1}\le C_pr^{p-1},\\
 0<r<M/2&\ \Longrightarrow\ \inf_{0\le\theta\le1}|a+\theta(b-a)|\ge M/2,\quad |J_p(a)-J_p(b)|\le C_pM^{p-2}r\le C_pr^{p-1}.
\end{aligned}
\]
For $p\ge2$, use $\|DJ_p(z)\|\le C_p|z|^{p-2}$ on the joining segment; the case $a=b$ is immediate. H\"older's inequality gives
\[
 \|J_p(a)-J_p(b)\|_{L^{p'}(\nu)}\le
 \begin{cases}
 C_p\|a-b\|_{L^p(\nu)}^{p-1},&1<p\le2,\\
 C_p(\|a\|_{L^p(\nu)}+\|b\|_{L^p(\nu)})^{p-2}\|a-b\|_{L^p(\nu)},&p\ge2.
 \end{cases}
\]
Consequently,
\[
\begin{aligned}
 &\Psi_p(a+b)-\Psi_p(a)-\frac12\int J_p(a)\cdot b\dd\nu=\frac12\int_0^1\!\int[J_p(a+\theta b)-J_p(a)]\cdot b\dd\nu\dd\theta,\\
 &\left|\Psi_p(a+b)-\Psi_p(a)-D\Psi_p(a)[b]\right|\le\frac12\|b\|_{L^p(\nu)}\int_0^1\|J_p(a+\theta b)-J_p(a)\|_{L^{p'}(\nu)}\dd\theta=o(\|b\|_{L^p(\nu)}).
\end{aligned}
\]
Thus $\Psi_p\in C^1$, and
\[
 \|\delta\eta\|_{L^p(\nu)}=[\eta]_{K,p}\le\|\eta\|_{\V_0},\quad\delta(u_0+\eta)=\delta u_0+\delta\eta\quad\Longrightarrow\quad \Ep\in C^1(u_0+\V_0;\R).
\]

\emph{Rotations.} Set $R_\theta=(e^{\theta B}-I)/\theta-B$. Then
\[
\begin{gathered}
 |v_\theta|=|v|,\quad v_\theta=v\text{ on }\Om^c,\quad\operatorname{supp}R_\theta\subset\operatorname{supp}B\Subset\Om,\\
 \|R_\theta\|_{C^1(\R^d)}\le C_B|\theta|,\quad[R_\theta]_{K,p}\le C\|R_\theta\|_{C^1(\R^d)}\to0.
\end{gathered}
\]
The last bound uses the general multiplier estimate in the proof of Lemma~\ref{lem:cancellation}. Hence
\[
\begin{aligned}
 \|R_\theta v\|_2&\le\|R_\theta\|_\infty\|v\|_2\to0,\\
 [R_\theta v]_{K,p}&\le\|R_\theta\|_\infty[v]_{K,p}+\|v\|_\infty[R_\theta]_{K,p}\to0,\\
 \|\nabla(R_\theta v)\|_2&\le\|\nabla R_\theta\|_\infty\|v\|_2+\|R_\theta\|_\infty\|\nabla v\|_2\to0.
\end{aligned}
\]
Since the variations are supported away from $\partial\Om$,
\[
 \frac{v_\theta-v}{\theta}-Bv=R_\theta v\to0\text{ in }\V_0,\quad\left.\frac\dd{\dd\theta}\Ep(v_\theta)\right|_0=\Ep'(v)[Bv].
\]
For $|v|\le1$, bounded target derivatives and dominated convergence give
\[
 \left|D_zW(x,v_\theta)\cdot Bv_\theta\right|\le C_W\|B\|_\infty\in L^1(\Om),\quad
 \left.\frac\dd{\dd\theta}\int_\Om W(x,v_\theta)\dd x\right|_0=\int_\Om D_zW(x,v)\cdot Bv\dd x.
\]

\emph{Ambient directions.} The closed-diagonal argument gives the Banach space
\[
 \mathcal X=\{\eta\in\V_0:\eta|_\Om\in L^4(\Om)\},\quad\|\eta\|_{\mathcal X}=\|\eta\|_{\V_0}+\|\eta\|_4,\quad\V_g\cap L^4(\Om)=u_0+\mathcal X.
\]
Both extensions $U$ used in Section~\ref{sec:GL} satisfy
\[
\begin{gathered}
 \|D_z^2U\|_\infty<\infty,\quad |D_zU(x,v)|\le C(1+|v|),\quad\|D_zU(\cdot,v)-D_zU(\cdot,b)\|_2\le C\|v-b\|_2,\\ \left|\int_\Om[U(x,v+\eta)-U(x,v)-D_zU(x,v)\cdot\eta]\dd x\right|\le C\|\eta\|_2^2.
\end{gathered}
\]
For fixed $\varepsilon>0$, the power estimate with $p=4$ gives
\[
\begin{gathered}
 \mathscr G_\varepsilon(v):=\int_\Om G_\varepsilon(v)\dd x=\frac{|\Om|-2\|v\|_2^2+\|v\|_4^4}{4\varepsilon^2},\quad\mathscr G_\varepsilon\in C^1(L^4(\Om);\R),\\
 D\mathscr G_\varepsilon(v)[\eta]=\varepsilon^{-2}\int_\Om(|v|^2-1)v\cdot\eta\dd x,\quad (|v|^2-1)v\in L^{4/3}(\Om).
\end{gathered}
\]
Thus $\E_\varepsilon$ and the time-step functional are $C^1$ on $u_0+\mathcal X$. At a minimizer,
\[
\begin{gathered}
 z^n+\theta\eta\in u_0+\mathcal X\quad(\theta\in\R,\ \eta\in\mathcal X),\\
 0=\E_\varepsilon'(z^n)[\eta]+h^{-1}(z^n-z^{n-1},\eta)_{\Hh}\quad(\eta\in\mathcal X),\\
 \V_0\cap L^\infty\subset\mathcal X,\quad z^{n-1}-z^n,\ Bz^n\in\mathcal X.
\end{gathered}
\]
All directions retain zero prescribed data.
\end{proof}

\subsection{The affine Dirichlet space}
\begin{lemma}[Precise affine nonlocal and mixed Dirichlet space]\label{lem:exterior-affine-detailed}
Under Section~\ref{sec:setting}, fix $u_0\in\mathcal A$ and set
\[
\begin{aligned}
 X=\{\eta:\;&\eta=0\text{ on }\Om^c,\quad\eta|_\Om\in L^2(\Om),\quad[\eta]_{K,p}<\infty,\quad\eta|_\Om\in H^1_0(\Om;\R^m)\},\\
 \|\eta\|_{X}={}&\|\eta\|_2+[\eta]_{K,p}+\|\nabla\eta\|_2.
\end{aligned}
\]
Then
\[
\begin{gathered}
 X=\V_0\hookrightarrow L^p(\R^d),\quad\|\eta\|_{X}+\|\eta\|_p\asymp\|\eta\|_{X},\\
 X\text{ is a separable reflexive Banach space},\quad\V_g=u_0+X,\\
 X=\overline{C_c^\infty(\Om;\R^m)}^{\,\|\cdot\|_{X}+\|\cdot\|_p}.
\end{gathered}
\]
The closure uses full zero extensions, including at $sp=1$. All assertions hold componentwise for matrices. In particular,
\[
 \begin{gathered}
 u\in\mathcal A,\quad\xi\in X\cap L^\infty,\quad\xi\cdot u=0
 \end{gathered}
 \Longrightarrow
 \left\{
 \begin{gathered}
 B=\xi\otimes u-u\otimes\xi\in X(\so(m)),\\
 Bu=\xi.
 \end{gathered}\right.
\]
\end{lemma}
\begin{proof}
Every field in $X$ is understood as its zero extension to $\R^d$. We first recover its $L^p$ norm from the interaction seminorm, then use the resulting Sobolev description to prove closedness and density.

\emph{1. Control of the norms.}
Choose $R>0$ such that $\Om\subset B_R(0)$, and put $S=B_{3R}(0)\setminus B_{2R}(0)\subset\Om^c$. For $x\in\Om$ and $y\in S$, we have $\eta(y)=0$ and $|x-y|\le4R$. The kernel lower bound and symmetry therefore give
\[
\begin{aligned}
 [\eta]_{K,p}^p&\ge 2\int_\Om\!\int_S K(x,y)|\eta(x)|^p\dd y\dd x\ge \frac{2c_K|S|}{(4R)^{d+sp}}\|\eta\|_{L^p(\Om)}^p.
\end{aligned}
\]
Thus $\eta\in L^p(\R^d)$, with $\|\eta\|_{L^p(\R^d)}\le C[\eta]_{K,p}$.

Since $\delta\eta=0$ on $\Om^c\times\Om^c$, kernel comparability yields
\[
 c_K[\eta]_{W^{s,p}(\R^d)}^p\le[\eta]_{K,p}^p\le C_K[\eta]_{W^{s,p}(\R^d)}^p.
\]
The zero-extension characterization of $H^1_0(\Om)$ gives
\[
 \eta|_\Om\in H^1_0(\Om),\quad\eta=0\text{ on }\Om^c\quad\Longleftrightarrow\quad\eta\in H^1(\R^d),\quad\eta=0\text{ on }\Om^c.
\]
Combining these facts, we obtain
\[
 \|\eta\|_{X}\asymp\|\eta\|_{L^2(\Om)}+\|\eta\|_{H^1(\R^d)}+\|\eta\|_{W^{s,p}(\R^d)}.
\]
In particular, adding $\|\eta\|_{L^p(\Om)}$ to the defining norm produces an equivalent norm.

\emph{2. Completeness, separability, and reflexivity.}
The preceding norm equivalence identifies $X$ with a subspace of $L^2(\Om)\times H^1(\R^d)\times W^{s,p}(\R^d)$. We check that this subspace is closed. Suppose its components converge:
\[
 \eta_j|_\Om\to a\text{ in }L^2(\Om),\quad\eta_j\to b\text{ in }W^{s,p}(\R^d),
\]
and $\eta_j\to c$ in $H^1(\R^d)$. Convergence in $W^{s,p}(\R^d)$ preserves the zero exterior value, so $b=0$ on $\Om^c$. Both interior limits are limits of the same sequence in $\mathcal D'(\Om)$; hence $b|_\Om=a$. The global distributional limits also agree, so $c=b$, and the zero-extension characterization gives $b|_\Om\in H^1_0(\Om)$. Therefore $b\in X$ and $\eta_j\to b$ in its norm.

The image is thus a closed subspace of a finite product of separable reflexive Banach spaces. It is itself complete, separable, and reflexive. Moreover, restriction to $\Om$ is injective on zero-exterior fields, and
\[
 \|\eta\|_{\Hh}\le(w^*)^{1/2}\|\eta\|_{L^2(\Om)}\le(w^*)^{1/2}\|\eta\|_{X}.
\]

\emph{3. Smooth density.}
The time-independent zero-extension version of Lemma~\ref{lem:mixed-density-detailed} gives $\eta_j\in C_c^\infty(\Om;\R^m)$ whose zero extensions converge in $L^2(\R^d)$, $H^1(\R^d)$, and $W^{s,p}(\R^d)$. By Step~1,
\[
 \|\eta_j-\eta\|_{X}+\|\eta_j-\eta\|_{L^p(\Om)}\to0.
\]
For bounded $\eta$, the approximating functions also satisfy $\sup_j\|\eta_j\|_\infty\le C\|\eta\|_\infty$. Conversely, every such norm limit remains in $X$ by Step~2. This proves the claimed closure identity, including at $sp=1$.

\emph{4. The affine identity.}
Let $v\in \V_g$ and set $\eta=v-u_0$. The two maps have the same prescribed data, so
\[
 \eta=0\text{ on }\Om^c,\quad\eta|_\Om\in L^2(\Om),\quad\operatorname{tr}\eta=0.
\]
Minkowski's inequality gives
\[
 [\eta]_{K,p}\le[v]_{K,p}+[u_0]_{K,p}<\infty,
\]
and therefore $\eta\in X$. Conversely, for $\eta\in X$, Step~1 implies $\eta|_\Om\in W^{s,p}(\Om)$; hence $v=u_0+\eta$ has the required interior regularity. In addition,
\[
 [v]_{K,p}\le[u_0]_{K,p}+[\eta]_{K,p}<\infty,\quad v=g_{\rm ext}\text{ on }\Om^c,
\]
and $\operatorname{tr}v=g_\partial$. Thus $v\in \V_g$, proving $\V_g=u_0+X$.

\emph{5. Admissibility of the skew generator.}
For $u,\xi$ as in the statement, set $B=\xi\otimes u-u\otimes\xi$. Since $|u|=1$ and $\xi\cdot u=0$,
\[
 B^T=-B,\quad B=0\text{ on }\Om^c,\quad Bu=\xi|u|^2-u(\xi\cdot u)=\xi.
\]
The product estimates give
\[
\begin{aligned}
 [B]_{K,p}&\le2[\xi]_{K,p}+2\|\xi\|_\infty[u]_{K,p}<\infty,\quad\|B\|_{L^r(\Om)}&\le2\|\xi\|_{L^r(\Om)}\quad(r=2,p).
\end{aligned}
\]
It remains to verify the zero trace. Use the bounded $H^1$ extension $\bar u=E(u|_\Om)$ fixed before Lemma~\ref{lem:mixed-density-detailed}, and let $\widetilde\xi$ be the zero extension of $\xi|_\Om$. The bounded-product rule gives
\[
 \bar B:=\widetilde\xi\otimes\bar u-\bar u\otimes\widetilde\xi\in H^1(\R^d),\quad\bar B|_\Om=B,\quad \bar B=0\text{ on }\Om^c.
\]
This gives $B|_\Om\in H^1_0(\Om)$ and hence $B\in X(\so(m))$.
\end{proof}

\subsection{Equivalence of angular and tangent testing}\label{subsec:tangent-ambient}
\begin{lemma}[Equivalence with tangent testing]\label{lem:tangent}
Under Section~\ref{sec:setting}, suppose
\[
\begin{gathered}
 u|_\Om\in L^\infty(0,T;\V)\cap H^1(0,T;\Hh),\quad u-u_0\in L^\infty(0,T;\V_0),\quad u(t)\in\mathcal A\quad(0\le t\le T).
\end{gathered}
\]
Let $\mathscr T_u$ consist of fields $\xi$, zero on $\Om^c$, with
\[
\begin{gathered}
 \operatorname{supp}_t\xi\Subset(0,T),\quad\xi\in L^\infty(\Om\times(0,T))\cap L^2(0,T;\Hh),\quad\xi\cdot u=0,\\
 \int_0^T\bigl(\|\xi\|_{L^p(\Om)}^p+[\xi]_{K,p}^p\bigr)\dd t<\infty,\quad \xi|_\Om\in L^2(0,T;H^1_0(\Om;\R^m)).
\end{gathered}
\]
Then
\[
 \eqref{eq:weak-general}\quad\Longleftrightarrow\quad\int_0^T\bigl\{(u_t,\xi)_{\Hh}+\E'(u)[\xi]\bigr\}\dd t=0\quad(\xi\in\mathscr T_u).
\]
In particular, $\zeta\in C_c^\infty(\Om\times(0,T);\R^m)\Longrightarrow P_u\zeta\in\mathscr T_u$.
\end{lemma}
\begin{proof}
\emph{1. The necessary part.} Assume first the angular identity \eqref{eq:weak-general}. For $\xi\in\mathscr T_u$, we construct an energy-class skew generator and approximate it by smooth skew fields. Define
\begin{equation}\label{eq:tangent-generator}
 B=\xi\otimes u-u\otimes\xi,\quad B^T=-B,\quad Bu=\xi|u|^2-u(\xi\cdot u)=\xi,
\end{equation}
where $(a\otimes b)c=a(b\cdot c)$. The product estimates give
\[
\begin{aligned}
 \|B\|_\infty\le2\|\xi\|_\infty,\quad B=0\text{ on }\Om^c,\quad [B]_{K,p}&\le2[\xi]_{K,p}+2\|\xi\|_\infty[u]_{K,p},\quad |\nabla B|\le2(|\nabla\xi|+|\xi|\,|\nabla u|).
\end{aligned}
\]
Apply the bounded extension $E$ at almost every time and put $\bar u(t)=E(u(t)|_\Om)$. With the zero extension $\widetilde\xi(t)$,
\[
\begin{gathered}
 \bar B(t):=\widetilde\xi(t)\otimes\bar u(t)-\bar u(t)\otimes\widetilde\xi(t)\in H^1(\R^d),\\
 \bar B(t)=0\text{ on }\Om^c,\quad \bar B(t)|_\Om=B(t)\quad\Longrightarrow\quad B(t)|_\Om\in H^1_0(\Om).
\end{gathered}
\]
Thus $B(t)\in\V_0$ for almost every $t$. To verify the time-integrated hypotheses of Lemma~\ref{lem:mixed-density-detailed}, write $\Om_T=\Om\times(0,T)$, the assumptions on $u$ give
\[
 U_T:=\left(\int_0^T[u(t)]_{K,p}^p\dd t\right)^{1/p}\le T^{1/p}\bigl([u_0]_{K,p}+\|u-u_0\|_{L^\infty(0,T;\V_0)}\bigr)<\infty.
\]
Hence
\[
\begin{aligned}
 &\|B\|_{L^r(\Om_T)}\le2\|\xi\|_{L^r(\Om_T)}\quad(r=2,p), \quad \|\nabla B\|_{L^2(\Om_T)}\le2\|\nabla\xi\|_{L^2(\Om_T)}+2\|\xi\|_\infty\|\nabla u\|_{L^2(\Om_T)}<\infty\\
 &\left(\int_0^T[B(t)]_{K,p}^p\dd t\right)^{1/p}\le2\left(\int_0^T[\xi(t)]_{K,p}^p\dd t\right)^{1/p}+2\|\xi\|_\infty U_T<\infty.
\end{aligned}
\]
$B(t)|_\Om$ is strongly $L^2$ measurable by Fubini, and $\beta(t):=\|B(t)\|_{\V_0}$ is measurable and finite almost everywhere by Tonelli and the local product rule. Set
\[
 E_N=\{t:\beta(t)\le N\},\quad B^{(N)}=\mathbf1_{E_N}B.
\]
The measurable version of Lemma~\ref{lem:weak-spatial-continuity}, applied componentwise to the zero-data space, gives
\[
 B^{(N)}\in L^\infty(0,T;\V_0),\quad B^{(N)}(t)\longrightarrow B(t)\text{ in }\V_0\quad\text{for a.e. }t.
\]
Thus $B$ is strongly $\V_0$ measurable. The norm equivalence in Lemma~\ref{lem:exterior-affine-detailed} and the displayed time estimates imply
\[
 B\in\mathscr Y_T(\R^d),\quad\operatorname{supp}_t B\subset\operatorname{supp}_t\xi\Subset(0,T).
\]
This justifies the simultaneous zero-extension approximation used below; the same measurability argument applies to the bounded matrix energy tests. For vector or matrix zero-data fields, use the norm
\[
 \|B\|_{\mathscr X_T}=\|B\|_{L^2(\Om_T)}+\left(\int_0^T[B]_{K,p}^p\dd t\right)^{1/p}+\|\nabla B\|_{L^2(\Om_T)}.
\]
For a smooth skew field $C$, define the cancelled functional by
\[
\begin{aligned}
 F_u(C):={}&\int_0^T(u_t,Cu)_{\Hh}\dd t+\int_{\Om_T}D_zW(x,u)\cdot Cu\dd x\dd t+\int_{\Om_T}\sum_{i,j}a^{ij}\partial_i u\cdot(\partial_jC)u\dd x\dd t\\
 &+\frac12\int_0^T\!\iint_{Q_\Om}KJ_p(\delta u)\cdot\delta C\,u(y,t)\dd x\dd y\dd t.
\end{aligned}
\]
By \eqref{eq:local-cancel}--\eqref{eq:nonlocal-cancel}, this equals the original angular pairing for smooth skew fields. The same formula is well-defined for the energy-class skew generator $B$ above, and H\"older's inequality gives
\[
\begin{aligned}
 |F_u(B)|&\le \left((w^*)^{1/2}\|u_t\|_{L^2(0,T;\Hh)} +\|D_zW(\cdot,u)\|_{L^2(\Om_T)}\right)\|B\|_{L^2(\Om_T)}+a^*\|\nabla u\|_{L^2(\Om_T)}\|\nabla B\|_{L^2(\Om_T)}\\
 &\quad+\frac12\left(\int_0^T[u]_{K,p}^p\dd t\right)^{(p-1)/p}\left(\int_0^T[B]_{K,p}^p\dd t\right)^{1/p}\le C_{u,T}\|B\|_{\mathscr X_T}.
\end{aligned}
\]
This estimate defines a continuous linear functional on zero-data skew energy fields.

Lemmas~\ref{lem:mixed-density-detailed} and~\ref{lem:exterior-affine-detailed} give
\[
\begin{gathered}
 B_j\in C_c^\infty(\Om_T;\so(m)),\quad\|B_j-B\|_{\mathscr X_T}\to0,\quad B_j\to B\text{ a.e.},\quad \sup_j\|B_j\|_\infty<\infty,\\
 0=\lim_jF_u(B_j)=F_u(B)=\int_0^T\bigl\{(u_t,\xi)_{\Hh}+\E'(u)[\xi]\bigr\}\dd t.
\end{gathered}
\]
To identify the last pairing, choose the same approximating functions with the full zero-extension convergence of Lemma~\ref{lem:mixed-density-detailed}.
Kernel comparability gives
\[
 \|B_j-B\|_{\mathscr X_T}\le C\|B_j-B\|_{\mathscr Y_T(\R^d)}\to 0.
\]
With $H_j=B_j-B$, the product identities are
\[
 \delta(H_ju)=(\delta H_j)u(y,t)+H_j(x,t)\delta u,\quad\nabla(H_ju)=(\nabla H_j)u+H_j\nabla u.
\]
The first terms converge strongly by the displayed norm convergence; the second terms converge by dominated convergence, using $\sup_j\|H_j\|_\infty<\infty$, $H_j\to0$ a.e., and the integrability of $K|\delta u|^p$ and $|\nabla u|^2$. The ordinary $L^2$ product norm also tends to zero. Hence $B_ju\to Bu=\xi$ in the energy test norms, and H\"older's inequality passes each original pairing to the limit.

\emph{2. The converse and projected smooth tests.} Conversely, for every smooth angular test $B$,
\[
 \xi=Bu\in\mathscr T_u\quad\Longrightarrow\quad\int_0^T\bigl\{(u_t,Bu)_{\Hh}+\E'(u)[Bu]\bigr\}\dd t=0.
\]
The same implication applies to every bounded skew field $B$ with $\operatorname{supp}_t B\Subset(0,T)$, $B(t)\in\V_0(\so(m))$ for a.e.\ $t$, and $\|B\|_{\mathscr X_T}<\infty$, since
\[
\begin{gathered}
 \xi\cdot u=0,\quad \|\xi\|_{L^r(\Om_T)}\le\|B\|_{L^r(\Om_T)}\quad(r=2,p),\\
 [\xi]_{K,p}\le\|B\|_\infty[u]_{K,p}+[B]_{K,p},\quad |\nabla\xi|\le|\nabla B|+\|B\|_\infty|\nabla u|,\\
 \widetilde B\,E(u|_\Om)\in L^2(0,T;H^1(\R^d)),\quad\widetilde B\,E(u|_\Om)=0\text{ on }\Om^c.
\end{gathered}
\]
These estimates give $\xi\in\mathscr T_u$. Finally, for smooth interior $\zeta$,
\[
\begin{gathered}
 P_u\zeta=\zeta-(u\cdot\zeta)u,\quad u\cdot P_u\zeta=0,\quad\operatorname{supp}P_u\zeta\subset\operatorname{supp}\zeta,\\
 [P_u\zeta]_{K,p}\le2[\zeta]_{K,p}+2\|\zeta\|_\infty[u]_{K,p},\quad
 |\nabla(P_u\zeta)|\le2|\nabla\zeta|+2\|\zeta\|_\infty|\nabla u|.
\end{gathered}
\]
Hence $P_u\zeta\in\mathscr T_u$.
\end{proof}

\section*{Acknowledgements}
Y. Zheng is supported by NSF of China (No. 12671246). 
\section*{Data Availability}
Data sharing not applicable to this article as no datasets were generated or analysed during
the current study.
\section*{Statements and Declarations}
The authors declare that there are no competing interests with respect to the research,
authorship, and publication of this article.

\end{document}